\documentclass[a4paper,12pt,oneside,reqno]{amsart}
\usepackage{hyperref}
\usepackage[headinclude,DIV13]{typearea}
\areaset{15.1cm}{25.0cm}
\usepackage{txfonts,amssymb,amsmath,amsthm,bbm}

\usepackage[latin1] {inputenc}
\usepackage{graphicx, psfrag}
\usepackage{xcolor}
\usepackage{subfigure}

\newtheorem{theorem}{Theorem}[section]
\newtheorem{lemma}[theorem]{Lemma}
\newtheorem{proposition}[theorem]{Proposition}

\newtheorem{remark}[theorem]{Remark}

\definecolor{bbm}{RGB}{51,153,0}
\definecolor{above}{RGB}{128,0,128}
\definecolor{below}{RGB}{102,0,204}
\definecolor{cascade}{RGB}{204,0,0}
\definecolor{iid}{RGB}{153,51,0}
\definecolor{darkgreen}{rgb}{0,.6,0}
\definecolor{darkagenta}{rgb}{.5,0,.5}
\definecolor{darkred}{rgb}{1,0,0}
\definecolor{darkblue}{rgb}{0,0,.4}
\definecolor{black}{rgb}{0,0,0}
\definecolor{white}{rgb}{1,1,1}

\def\paragraph#1{\noindent \textbf{#1}}

\numberwithin{equation}{section}

\def\d{\mathrm{d}}
\def\dd{\mathtt{d}}

\def\<{\langle}
\def\>{\rangle}

\def\b{\beta}
\def\e{\epsilon}

\def\g{\gamma}

\def\l{\lambda}

\def\s{\sigma}
\def\t{\tau}

\def\R{{\mathbb R}}  
\def\N{{\mathbb N}}  
\def\P{{\mathbb P}}

\def\E{{\mathbb E}}

\def\T{{\mathbb T}}

\let\cal=\mathcal

\def\KK{{\cal K}}

\def\MM{{\cal M}}

\def\PP{{\cal P}}

 \def \b {{\beta}}
 \def \s {{\sigma}}

 \def \t {{\tau}}

 \def \g {{\gamma}}
 \def \l {{\lambda}}
 \def \d {{\delta}}

 \def \ba {\begin{array}}
 \def \ea {\end{array}}

 \def \cC {{\cal C}}

 \def \cF {{\cal F}}

 \def \cP {{\cal P}}

 \newcommand{\be}{\begin{equation}}
 \newcommand{\ee}{\end{equation}}

\newcommand{\bea}{\begin{eqnarray}}
\newcommand{\eea}{\end{eqnarray}}
\def\TH(#1){\label{#1}}\def\thv(#1){\ref{#1}}
\def\Eq(#1){\label{#1}}\def\eqv(#1){(\ref{#1})}

\def \1{\mathbbm{1}}

\def \bz {{\boldsymbol z}}
\def \bx{{\boldsymbol x}}
\def \by{{\boldsymbol y}}

\def\eee{{\mathrm e}}
\def\ddd{{\mathrm d}}

\def \log{\ln}

\newcommand\prox{\mathrm {prox}}
\newcommand{\K}{\mathcal{K}}
\newcommand{\Kn}{\mathcal{K}_n}
\newcommand{\Vn}{\mathcal{V}_n}
\newcommand{\argmax}{\operatorname*{argmax}}
\newcommand{\osc}{\operatorname{osc}}
\newcommand{\TV}{\operatorname{TV}}
\newcommand{\norm}[1]{\lVert #1\rVert_2}
\newcommand{\tb}{\bar\tau}

\begin{document}
\def\argmin{\mathrm{argmin}}

\title[Markovian self-repellent branching random walk]{Markovian self-repellent branching random walk}

\author[A. Bovier]{Anton Bovier}
\address{A. Bovier,
Institut f\"ur Angewandte Mathematik, Rheinische Friedrich-Wilhelms-Universit\"at Bonn, 
Endenicher Allee 60, 53115 Bonn, Germany}
\email{bovier@uni-bonn.de}

\author[L. Hartung]{Lisa Hartung}
\address{L. Hartung,
Institut f\"ur Mathematik, Johannes Gutenberg-Universit\"at Mainz,
Stau\-dingerweg 9, 55128 Mainz, Germany \& RMU Co-Affiliate of Technical University Darmstadt, Germany}
\email{lhartung@uni-mainz.de}

\author[F. den Hollander]{Frank den Hollander}
\address{F. den Hollander,
Mathematisch Instituut, Universiteit Leiden,
Einsteinweg 55, 2333 CC Leiden, The Netherlands}
\email{denholla@math.leidenuniv.nl}

\date{\today}

\begin{abstract}
We consider a discrete-time binary branching random walk with independent standard
Gaussian increments, starting from a single particle at the origin, in which every
pair of particles that come within a certain distance of each other is penalised.
We analyse a Markovian version of this process, in which the penalty acts on the
transition kernels. We show that the empirical distribution of the locations of the $2^n$
particles at time $n$ scaled by $2^{-n/3}$ converges in Wasserstein-$2$-distance to
an absolutely continuous limit. The limiting density is a cut-off parabola, known
as the Barenblatt profile. This convergence holds both along the most likely trajectory and,
almost surely, along the trajectory of the process itself, with Gaussian tail
bounds that are uniform in time. The sequence of most likely profiles is a
discrete-time and time-dependent Jordan--Kinderlehrer--Otto scheme on a space of
quantile functions. We show that each step of this scheme is a strict contraction,
and that the scheme converges to the unique fixpoint of the limiting map, without a
compactness argument for the sequence of profiles.
\end{abstract}

\thanks{AB was supported by DFG (German Research Foundation) under Germany's Excellence Strategy - GZ 2047/1, Projekt-ID 390685813 and through Project-ID 211504053 - SFB 1060. LH was supported by DFG through Project-ID 233630050-TRR 146, Project-ID 443891315 within SPP 2265, and Project-ID 446173099. FdH was supported by NWO (Dutch Research Foundation) through Gravitation Grant NETWORKS 024.002.003 and by the Alexander von Humboldt Foundation. We thank Stefan M\"uller for participation in the early phase of this project.}

\subjclass[2020]{60J80, 60G70, 82B44} 
\keywords{Branching random walk, self-repulsion, optimal profile, optimal mass transport, Wasserstein distance, gradient flow} 

\maketitle


\section{Introduction}
\label{sec:intro}


\subsection{Background}

Branching random walk and branching Brownian motion are fundamental processes that describe the spatial evolution of populations of reproducing individuals. Over the past decades, there have been numerous studies investigating the fine structure of the advancing fronts in these processes (see e.g.\ \cite{B_M,LS,chauvin88,chauvin90,ABK_G,ABK_P,ABK_E,ABBS,CHL17,bbm-book}). As models for real-life systems, they suffer from the fact that the number of particles grows exponentially in time, while the spatial spread of the particles grows only linearly in time, leading to excessive particle densities. Several modifications of such models have been proposed that remedy this problem, via the addition of mechanisms that control population growth via selection rules or local competitive interactions (see e.g.\ \cite{BD97,Mallein17,CorMal17,maillard2020}). 

Another way to tackle the problem of rapidly increasing particle densities is to add a penalty to the law of the process that suppresses the probability of configurations where particles are packed together too densely. In \cite {BovHar23}, this was done for branching Brownian motion, where the strategy to avoid the penalty is to delay branching and thereby keep the population size down. A natural question is to ask what will happen when that option is excluded. 

In \cite{BHdH2024}, a discrete-time Gaussian branching random walk $X$ on $\R$,
\be
X = \big(X_i(n)\colon\,1 \leq i \leq 2^n,n\in\N_0\big),
\ee 
was studied, starting from a single particle at $0$ and with independent standard Gaussian increments, subject to a penalty function
\be\Eq(int.1)
I_{N,\e}(X) = \sum_{n=1}^N \sum_{ {1 \leq i,j \leq 2^n} \atop {i \neq j} } \1_{|X_i(n)-X_j(n)| <\e}
\ee
with $N\in\N$ a finite time horizon, $\e$ the interaction range, and $X_i(n)$ the position of particle $i$ at time $n$. The law of $X$ was given by the tilted measure
\be\Eq(tilt.1)
P_{N,\b,\e}(\cdot) = \frac{1}{Z_{N,\b,\e}} \,\E\left[\1_{X \in\,(\cdot)}\,\eee^{-\b I_{N,\e}(X)}\right]
\ee
with $\P$ the law of the branching random walk and 
\be\Eq(part.1) 
Z_{N,\b,\e} = \E\left[\eee^{-\b I_{N,\e}(X)}\right]
\ee
the normalising partition function. Note that $P_{N,\b,\e}$ is a \emph{polymer measure}, i.e., $P_{N,\b,\e}$ is not the projection of $P_{N+1,\b,\e}$ from the space of trajectories of length $N+1$ to the space of trajectories of length $N$. In particular, the Radon-Nikodym derivative
\be
\frac{\ddd P_{N,\b,\e}}{\ddd\P}(X) = \frac{1}{Z_{N,\b,\e}}\,\eee^{-\b I_{N,\e}(X)}
\ee
is \emph{not} a martingale. In \cite{BHdH2024}, the most likely configuration $X$ under the law $P_{N,\b,\e}$ was identified in the limit as $N\to\infty$. Roughly, the particles in $X$ spread out rapidly over an interval of length $(\b\e)^{1/3}2^{2N/3}$, essentially in finite time, and subsequently stand still. The total cost of this optimal strategy is of order $(\b\e)^{2/3}2^{4N/3}$.

In the present paper, we analyse a version of a self-repelling branching random walk that is a \emph{Markov process}. To do so, we put the self-repulsion into the transition probabilities. 


\subsection{Model}

We denote the infinite binary tree by $\T$ and the finite binary subtree with $n$ generations by $\T^{(n)}$. We label the leaves of $\T$ by an infinite multi-index $\bx = (x_1x_2\dots) \in \{0,1\}^\N$, and write $\bx^{(n)}$ for the ancestor of $\bx$ in the $n$-th generation. The root of $\T$ is denoted by $\emptyset$, and $\T$ is endowed with the natural lexicographic order. Let $h\colon\,\T \rightarrow \R$ denote the collection of positions of all the particles, i.e., $h(\bx^{(n)})$ is the position of the ancestor of $\bx$ in the $n$-th generation. Let $h^{(n)}$ denote the set of positions of particles in the $n$-th generation. The increments $h(\bx^{(n)}j)-h(\bx^{(n)})$, $j=0,1$, are independent standard Gaussian random variables. Thus, the transition probability densities are 
\be\Eq(markov.1)
p\left(h^{(n+1)} \mid h^{(n)}\right) = (2\pi)^{-2^{n}} \eee^{-W_{n+1}(h)},
\ee
where
\be\Eq(markov.2)
W_{n+1}(h) = W_{n+1}\big(h^{(n)},h^{(n+1)}\big) = \tfrac12 \sum_{\bz^{(n)}\in \T^{(n)}}
\left[\left(h(\bz^{(n)}0)-h(\bz^{(n)})\right)^2+\left(h(\bz^{(n)}1)-h(\bz^{(n)})\right)^2\right].
\ee
The penalty functional is taken to be
\be\Eq(markov.3)
I_{n+1}(h) = I_{n+1}\big(h^{(n+1)}\big) = \sum_{ {\by^{(n+1)},\bz^{(n+1)} \in \T^{(n+1)}} \atop {\by^{(n+1)} \neq \bz^{(n+1)}} } \tau\left(h(\by^{(n+1)})-h(\bz^{(n+1)})\right)
\ee
with $\tau\colon\,\R \to \R$ non-negative and symmetric around $0$ and convex on $[0,\infty)$. We choose
\be
\tau = \bar{\tau} \ast \bar{\tau}  
\ee
for $\bar{\tau}\colon\,\R \to \R$ with 
\be
\bar{\tau}(u) = 1_{\big[-\tfrac12,\tfrac12\big]}(u), \qquad u \in \R.\,
\ee
Hence
\be\Eq(Tchoice)
\tau(u) = (1-|u|)_+.
\ee 
The crucial fact behind this choice of the interaction is that it gives convexity and lower semi-continuity properties that are essential for our convergence proof later on. The choice is otherwise flexible.

The transition probability densities of the penalised process are
\be\Eq(markov.4)
p^{(\b)}\left(h^{(n+1)} \mid h^{(n)}\right) 
= \frac{1}{Z_{n+1}^{(\b)}(h^{(n)})}\,\eee^{-\b I_{n+1}(h)-W_{n+1}(h)},
\ee
where 
\be\Eq(markov.5)
Z_{n+1}^{(\b)}(h^{(n)}) = \int_{\R^{2^{n+1}}} \eee^{-\b I_{n+1}(h)-W_{n+1}(h)}\,\ddd h^{(n+1)}.
\ee
In what follows, we write $\P_\b$ to denote the law of this Markov process. We refer to \eqv(markov.3) as the \emph{interaction cost} (which can be viewed as a collision local time) and to \eqv(markov.2) as the \emph{spreading cost}. 


\subsection{Reformulation in terms of empirical measures}

It will be convenient to describe the process on the level of \emph{empirical measures}. Let 
\be
\Eq(emp.1)
L_n = 2^{-n} \sum_{\bx^{(n)} \in \T^{(n)}} \d_{h(\bx^{(n)})}.
\ee 

\begin{lemma}
\label{lem:trans}
Under the law $\P$, $(L_n)_{n \in \N_0}$ is a time-inhomogeneous Markov chain with state space $\MM^{\PP}_{1}(\R)$, the set of point probability measures on $\R$, initial state $L_0 = \delta_0$, and transition kernel from time $n$ to time $n+1$ whose density is given by
\be\Eq(K.2)
K_n(\mu_n,\mu_{n+1}) = \sum_{\pi \in S(2^{n+1})}  \frac{1}{(2\pi)^{2^{n}}}
\exp\left(-\sum_{i=1}^{2^n} \left[\tfrac12(y_{\pi(2i-1)}-x_i)^2 + \tfrac12(y_{\pi(2i)}-x_i)^2\right] \right),
\ee   
where
\be\Eq(fgdef)
\mu_n = 2^{-n} \sum_{i=1}^{2^n} \d_{x_i}, \qquad 
\mu_{n+1} = 2^{-(n+1)} \sum_{j=1}^{2^{n+1}} \d_{y_j},
\ee
with $x_i$, $1 \leq i \leq 2^n$, and $y_j$, $1 \leq j \leq 2^{n+1}$, the locations of the particles at time $n$ and $n+1$, respectively, and $S(2^{n+1})$ the symmetric group on $2^{n+1}$ points.
\end{lemma}

\begin{proof}
Given that at time $n$ the $2^n$ particles of the branching random walk are at the points of $\mu_n$, at time $n+1$ there are $2^{n+1}$ particles at positions $x_i+Z_i, x_i+Z'_i$, $i=1,\ldots,2^{n}$, where $Z_i,Z_i'$ are i.i.d.\ standard normal random variables. These particles can be relabelled as $x_i+Z_i=w_{2i-1}, x_i+Z'_i=w_{2i}$, for which the point measure $2^{-n-1}\sum_{i=1}^{2^{n+1} }\d_{w_i}$ is equal to the point measure $\mu_{n+1}$, provided there exists a permutation $\pi\in S(2^{n+1})$ such that $w_i=y_{\pi(i)}$ for all $1 \leq i \leq 2^{n+1}$. Since these events are disjoint for different $\pi$, and the probability densities  for each matching are
\be\Eq(trans.1)
 \frac{1}{(2\pi)^{2^{n}}} 
\exp\left({-\tfrac12\sum_{i=1}^{2^n}\left[(x_i-y_{\pi (2i-1)})^2+(x_i-y_{\pi (2i)})^2\right]}\right)
\ee
we arrive at \eqv(K.2).
\end{proof}

Lemma~\ref{lem:trans} says that $L_n$ defined by \eqv(emp.1) evolves as
\be
\P\left(L_{n+1} = \mu_{n+1} \mid L_n=\mu_n\right) 
= \begin{cases}
K_n(\mu_n,\mu_{n+1}), &\text{if $ \mu_{n+1} \in \MM^{\PP}_{1,n+1}(\R), \mu_n \in \MM^{\PP}_{1,n}(\R)$},\\
0, &\text{else},
\end{cases}
\ee
where $\MM^{\PP}_{1,k}(\R)$, $k\in\N$, denotes the set of point probability measures on $\R$ with $2^k$ points each with weight $2^{-k}$. The interaction is a functional of the empirical distribution as well, namely,
$2^{2n} I_n(h)$ with 
\be\Eq(emp.2)
I_{n}(h) = I_{n}(L_n) =\int_\R L_n(\ddd x) \int_\R L_n(\ddd y)\,\tau(x-y) - 2^{-n}\tau(0),
\ee
where the last constant corrects for the inclusion of the diagonal terms. In what follows, we eliminate this constant by absorbing it into the normalisation. We therefore define the \emph{process with repulsion} as the Markov chain with transition probabilities
\be 
\Eq(new.1)
K^{(\b)}_n(\mu_n,\mu_{n+1}) = \frac{K_n(\mu_n,\mu_{n+1})\, \eee^{-\b2^{2(n+1)} I_{n+1}(\mu_{n+1})}}{Z_{n+1}^{(\b)}(\mu_n)},
\ee
where 
\be\Eq(new.2)
Z_{n+1}^{(\b)}(\mu_n) = \int_{\MM^{\PP}_{1,n+1}} K_n(\mu_n,\nu_{n+1})\, \eee^{-\b 2^{2(n+1)}I_{n+1}(\nu_{n+1})}\,\ddd\nu_{n+1}.
\ee
We denote the law of this Markov chain by $P^{(\b)}$.
Note that with our choice for the interaction,
\be
I_n(L_n)=\int_\R \ddd x\left(\bar \tau\ast L_n(x)\right)^2\equiv
I(\bar \tau\ast L_n).
\ee


\subsection{Main results}

Let
\be\Eq(Ln)
\bar L_n = 2^{-n} \sum_{\bx^{(n)} \in \T^{(n)}} \d_{2^{-n/3}h(\bx^{(n)})}
\ee
be the empirical distribution of the $2^n$ positions of the particles at time $n$ scaled by $2^{-n/3}$. Our first main theorem identifies the limit distribution of $\bar L_n$.

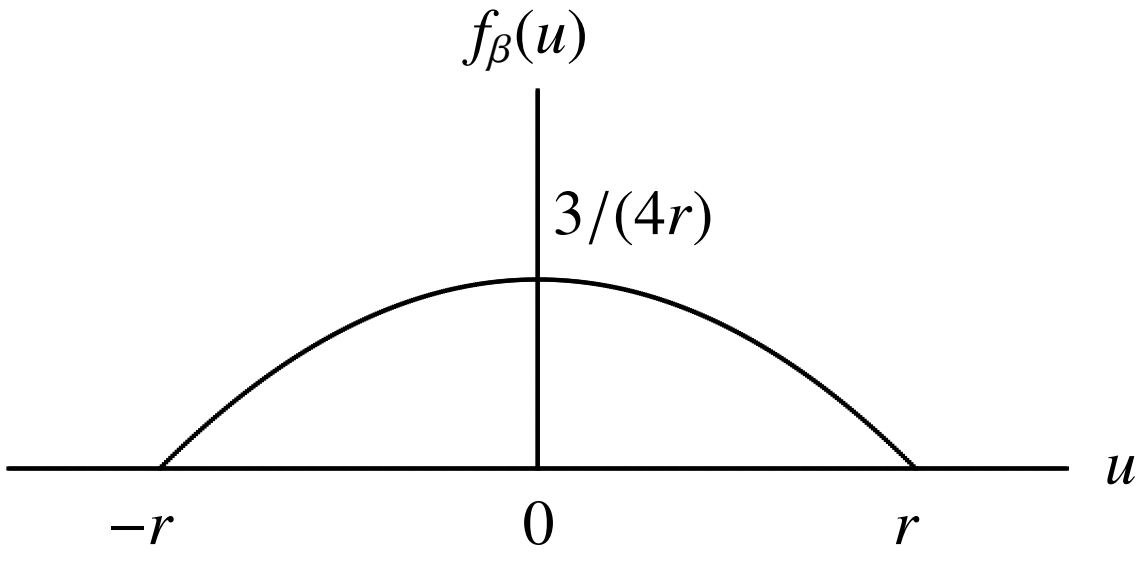
\begin{figure}[htbp]
\begin{center}
\setlength{\unitlength}{0.5cm}
\begin{picture}(8,6)(-3.5,0)
{\thicklines
\qbezier(-7,0)(0,0)(7,0)
\qbezier(0,-0)(0,2.5)(0,5)
\qbezier(-5,0)(0,5)(5,0)
}
\put(7.5,-.2){$u$}
\put(-1,5.5){$f_{\b}(u)$}
\put(-.2,-1){$0$}
\put(4.7,-1){$r$}
\put(-5.7,-1){$-r$}
\put(0.2,3.1){$3/(4r)$}
\end{picture}
\end{center}
\vspace{0.3cm}
\caption{\small Picture of $u \mapsto f_{\b}(u)$.}
\label{fig:parabola}
\end{figure}

\begin{theorem}[Most likely trajectories]
\TH(main.1)
For every $\b>0$, under the law $P^{(\b)}$ the most likely trajectories of $(\bar L_n)_{n\in\N_0}$ converge in 
the Wasserstein-2-distance $W_2$ to the absolutely continuous probability measure on $\R$ whose density is given by (see Fig.~\ref{fig:parabola})
\be\Eq(fid.1)
f_{\b}(u) =  \frac {\g}{4\b } (r^2-u^2)_+, \qquad u \in \R,
\ee
with 
\be\Eq(lisa.2alt)
r=(3\b/\g)^{1/3},
\ee
where $\g = 1-2^{-1/3}$. Here, the most likely trajectories are those where at each step the Markov chain selects the most likely states that it can visit next.
\end{theorem}

\begin{remark}{\rm 
In contrast to the polymer version of the model treated in \cite{BHdH2024}, the most likely trajectory is obtained by maximising \eqv(new.1) over $\mu_{n+1}$ given $\mu_n$, for every $n\in\N_0$. This greedy algorithm corresponds to the \emph{discrete gradient flow} associated with the cost function $h \mapsto \b I_n(h)+ W_n(h)$. The resulting iterative scheme turns out to be closely related to the classical Jordan-Kinderlehrer-Otto scheme \cite{JKO1998} that is used in the theory of Wasserstein gradient flows (see \cite{ambrosioGradientFlowsMetric2008}). The parabolic shape that emerges in \eqv(fid.1) is, within this context, known under the name of \emph{Barenblatt profile} \cite{Barenblatt1996}.}
\end{remark}

The idea behind Theorem~\thv(main.1) is that the particles spread out on scale $2^{n/3}$, in such a way that, asymptotically for large $n$, 
 $2^{n} f(u)\ddd u$ particles fall inside the interval $2^{n/3} \ddd u$, where $f$ is a density profile that does not depend on $n$. There is a tradeoff between the cost for the particles to follow the profile $f$ one unit of time and the contribution that the profile $f$ makes to $\b$ times the interaction cost per unit of time. The optimal profile turns out to be $f = f_{\b}$, as we will show later. Note that the spread-out scale equals the $\frac13$-power of the population size, while the local particle density equals the $\tfrac23$-power of the population size. The total cost up to time $n$ is of order $2^{5n/3}$ rather than $2^{2n}$, which shows that the rapid spreading out of the particles on scale $2^{n/3}$ pays off. 

In conclusion, the optimal strategy for the process is to behave like a \emph{deterministic explosion}: at each unit of time, the number of particles increases by a factor $2$, all the particles multiply their distance to the origin by a factor $2^{1/3}$, and the particle density increases everywhere by a factor $2^{2/3}$. The fact that the optimal profile has \emph{compact support} comes from the fact that the outward motion is very costly.  Note that, compared to the polymer model from \cite{BHdH2024}, the process spreads out less while the cost is more. This is due to the fact that in the polymer model the spreading occurs mostly at the beginning when only a few particles are around in anticipation of the final time horizon. This is impossible in the Markovian model.

Theorem~\thv(main.1) concerns a deterministic sequence of configurations. Our second main theorem shows that the branching process itself follows the same profile.

\begin{theorem}[Typical trajectories]
\TH(main.2)
Fix $\beta>0$. Let $\mu_\beta(\dd u)=f_\beta(u)\,\dd u$ with $f_\beta$ as in \eqv(fid.1), and let $\bar L_n$ be the rescaled empirical distribution \eqv(Ln) of the process under $P^{(\b)}$.
\begin{enumerate}
\item[(i)] 
$P^{(\b)}$-almost surely, $W_2(\bar L_n,\mu_\beta)=O(n^{3/2}2^{-n/3})$ as $n\to\infty$. In particular, $\bar L_n\to\mu_\beta$ almost surely, in $W_2$ and weakly.
\item[(ii)] 
There is a constant $A_\beta<\infty$ such that, for every $\lambda \geq 2$,
\begin{equation}
\label{intro:eq:intro-tail}
P^{(\b)}\left(\sup_{n\in\N} n^{-3/2}2^{n/3}\,W_2(\bar L_n,\mu_\beta) > A_\beta+\lambda\right) \leq 8\,\eee^{-\lambda^2}.
\end{equation}
\item[(iii)] 
For every $\epsilon>0$ and every $n>7$ with $\epsilon\,n^{-3/2}2^{n/3} \geq 2A_\beta+4$,
\begin{equation}
\label{intro:eq:intro-eps}
P^{(\b)}\left(\sup_{m \geq n} W_2(\bar L_m,\mu_\beta)>\epsilon\right)
\leq 8\exp\left(-\frac{\epsilon^2\,2^{2n/3}}{4n^3}\right).
\end{equation}
\end{enumerate}
\end{theorem}

\begin{remark}
\label{rem:typical-intro}
{\rm $\mbox{}$
\begin{enumerate}
 \item 
Theorem~\thv(main.1) and Theorem~\thv(main.2) are proved by the same mechanism. After rescaling, each step of the dynamics is a $2^{-1/3}$-contraction in the Wasserstein distance. The contraction does not come from the interaction: it comes from the population doubling while the profile is shrunk by $2^{-1/3}$. Errors made at individual steps are therefore damped geometrically, both for the most likely trajectory and for the typical trajectory.
\item 
The passage from the most likely to the typical trajectory requires only mild entropy considerations. Conditionally on the past, the law of the ordered configuration at time $n$ is strongly log-concave, up to the combinatorial factor counting the $(2^n)!$ ways to assign children to parents. Strong log-concavity gives concentration on the scale $2^{-n/3}$ after rescaling. The combinatorial factor, of size at most $\eee^{n2^n\ln2}$, is compensated by the action at deviations of order
$\sqrt n\,2^{-n/3}$.
\end{enumerate}
}
\end{remark}


\subsection{Heuristics}

Let us explain why the particles spread out over scale $2^{n/3}$. We focus on the choice in \eqv(Tchoice). If at time $n$ the cloud of particles is \emph{evenly distributed} over an interval $[-r_n,r_n]$, then each particle has order $2^n/2r_n$ particles at distances less than $1$, and so $I_{n}$ receives a contribution of order $2r_n\,(2^n/2r_n)^2 = 2^{2n}/2r_n$. On the other hand, to spread out the offspring of the particles at time $n$ that were distributed over an interval of size $r_{n-1}$, the particles that were at position $xr_{n-1}$ must move to position $x r_n$ for every $x \in [-1,1]$, which entails a displacement cost of order $\tfrac12(r_n-r_{n-1})^2x^2$ per particle, and a total displacement cost 
\be
2^n \int_{[-1,1]}\tfrac 12 \ddd x\,\tfrac12 (r_n-r_{n-1})^2x^2 = 2^n \tfrac16 (r_n-r_{n-1})^2.
\ee
Thus, we are looking for the critical point of the functional 
\be 
S_n(r_n) = \b\,\frac{2^{2n}}{2r_n} + 2^n\,\tfrac16\,(r_n-r_{n-1})^2.
\ee
Differentiating w.r.t. $r_n$, we get 
\be
-\b\,2^{2n}\,\frac{1}{2r_n^2} + 2^{n}\,\tfrac13\,(r_n-r_{n-1}) = 0,
\ee
or
\be
r_n-r_{n-1} = \b\,2^{n}\,\frac{3}{2r_n^2}.
\ee
Setting $r_n=2^{n/3} s_n$, we get
\be
s_n - 2^{-1/3} s_{n-1} = \b\,\frac{3}{2s_n^2}.
\ee
Iteration of this recursion, starting from $s_0=0$, gives $\lim_{n\to\infty} s_n = s$ with
\be
s = \left(\frac{3\b}{2\gamma}\right)^{1/3}, \qquad \gamma = 1-2^{-1/3},
\ee
the globally attracting fixed point of the map $T\colon\,[0,\infty) \to [0,\infty)$ given by $s_n=T(s_{n-1} )$. Note that $s$ equals $2^{-1/3}$ times the $r$ from \eqv(lisa.2alt). This factor is lost in the heuristics, which presume that the profile is flat rather than parabolic. 


\subsection{Outline}

In Section~\ref{sec:opttrans}, we identify the optimal permutation in the transition kernel. This leads to a classical optimal transport problem. In Section~\ref{sec:rescal}, we introduce the $2^{-n/3}$-scaling and identify the effective action functional for the rescaled empirical distributions. In Section~\ref{sec:fixpoint}, we introduce the limiting functional and show that the Barenblatt profile $f_\beta$ is the unique fixpoint of the corresponding map. In Section~\ref{sec:jko}, we map the problem to the cone of quantile functions in $L^2([0,1])$, where the recursion becomes a sequence of proximal maps. We show that these maps are strict contractions, and that the most likely trajectory converges to $f_\beta$, which proves Theorem~\thv(main.1). In Section~\ref{sec:typical}, we return to the branching process and prove Theorem~\ref{main.2}.

\section{Optimal mass transport}
\label{sec:opttrans}

We return to the description of the process in terms of its empirical measures and derive a formulation in terms of optimal transport formalism. 

As a first step towards finding the minimisers of the transition kernels \eqv(new.1), we determine the optimal permutation in the transition kernel \eqv(K.2). 

\begin{lemma}
\label{lem:optmass}
Let $\mu_n \in\MM^{\PP}_{1,n}(\R)$ and $\mu_{n+1}\in \MM^{\PP}_{1,n+1}(\R)$. Then
\be\Eq(Kscal.2)
\log K_n(\mu_n,\mu_{n+1}) = O(n\,2^n) - 2^n \int_0^1 \ddd x\, 
\left( F^{-1}_{\mu_n}(x)-F^{-1}_{\mu_{n+1}}(x)\right)^2,
\ee
where  $F_\mu$ denotes the cumulative distribution function of $\mu$ and $F^{-1}_\mu$ is its right-continuous generalised inverse, called the \emph{quantile function}.
\end{lemma}

\begin{remark}
\label{rem:obs}
{\rm It may seem strange at this point that the term $O(n2^n)$ in \eqv(Kscal.2) apparently is negligible. But, as we have already seen in Section \ref{sec:intro}, the points in $\mu_n$ live on scale $2^{n/3}$, and so the last term in \eqv(Kscal.2) is of order $2^{5/3 n}$ and dominates. Thus, at the level of the rescaled functionals, the error in the action is uniformly of order $O(n\,2^{-2n/3})$. This implies that the respective minimisers differ only by $O(\sqrt{n}\,2^{-n/3})$ in $L^2$ and converge to the same limit.}
\end{remark}
 
\begin{proof}
The proof uses \emph{optimal mass transport} (see \cite{RacRus98} for background). Define
\be\Eq(Wpidefs.2)
W_\pi(\mu_n,\mu_{n+1}) = \tfrac12 \sum_{i=1}^{2^n} \left[(y_{\pi(2i-1)}-x_i)^2 +(y_{\pi(2i)}-x_i)^2\right].
\ee
This can be written as a classical matching problem when we define the doubled-point empirical measure $\mu'_n = 2^{-(n+1)} \sum_{j=1}^{2^{n+1}} \d_{v_j}$, where $v_{2i-1} = x_i$ and $v_{2i}=x_i$ for $i=1,\dots,2^n$. It is well known that the order statistics give the optimal matching in this case. We may assume that the points in the initial process are ordered, i.e., $x_1<\dots <x_{2^n}$, which gives $v_1\leq\dots\leq v_{2^{n+1}}$. Let $\s$ be the ordered permutation such that $y_{\s(1)}<\dots<y_{\s(2^{n+1})}$. Then 
\be\Eq(sigma.1)
\inf_{\pi \in S(2^{n+1})} W_\pi(\mu_n,\mu_{n+1}) = \tfrac12 \sum_{j=1}^{2^{n+1}} \left(y_{\s(j)}-v_j\right)^2
= W_{\s}(\mu_n,\mu_{n+1}).
\ee
Define, for a point probability measure $\mu = 2^{-n} \sum_{i=1}^{2^n} \delta_{x_i}$, the cumulative distribution function 
\be
F_\mu(z) = \int_{-\infty}^z \mu(\ddd x) = 2^{-n} \sum_{i=1}^{2^n} \1_{x_i\leq z}, \qquad z \in \R.
\ee
Its right-continuous inverse is given by 
\be
F^{-1}_\mu(t) = \inf\{z\in\R\colon\, F_\mu(z)>t\}, \qquad t \in [0,1).
\ee
Note that $F_{\mu_n}(z)$ jumps by $2^{-n}$ at the atoms of $\mu_n$ in increasing order. Its inverse jumps at the points $k2^{-n}$ to the $(k+1)$-th smallest point. Hence
\be\Eq(niceterm.1)
W_{\s}(\mu_n,\mu_{n+1}) = 2^{n+1} \int_0^1 \tfrac12 \left(F^{-1}_{\mu_{n+1}}(t)-F^{-1}_{\mu_n}(t)\right)^2\,\ddd t.
\ee
Note that the factor $2^{n+1}$ accounts for the fact that the distance between jumps of $F^{-1}_{\mu_{n+1}}$ is $2^{-n-1}$. Now, clearly, 
\be 
(2\pi)^{-2^n} \eee^{-W_\s(\mu_n,\mu_{n+1})}
\leq K_n(\mu_n,\mu_{n+1})\leq 
(2^{n+1})!(2\pi)^{-2^n} \eee^{-W_\s(\mu_n,\mu_{n+1})},
\ee
and taking logarithms we get \eqv(Kscal.2). Note that $\log((2^{n+1})!)  = O(n2^n)$.
\end{proof}

\begin{remark}
{\rm By a change of variables $z=F^{-1}_{\mu_n}(t)$, in the case of atom-free measures, we have the alternative form 
\bea\nonumber
W_{\s}(\mu_n,\mu_{n+1}) &=& 2^n\int_{\R} \ddd F_{\mu_n}(z)\left(F^{-1}_{\mu_{n+1}}\left(F_{\mu_n}(z)\right)-z\right)^2\\
&=&2^n \int_\R \,\mu_n(\ddd x)\,\left(\l_{\mu_n,\mu_{n+1}}(x)-x\right)^2.
\eea
}
\end{remark}

The right-hand side of \eqv(niceterm.1) can be expressed in terms of the Wasserstein-$2$-metric. Recall that  the Wasserstein-2-metric $W_2$ between two probability measures $\mu,\nu$ is given by
\be\Eq(couple.1)
W_2^2(\mu,\nu) \equiv \inf_{\g\in\,C(\mu,\nu)} \int_{\R \times \R}  |x-y|^2 \g(\ddd x,\ddd y),
\ee
where $C(\mu,\nu)$ is the set of all couplings between $\mu$ and $\nu$. Then (see \cite{santambrogio2015}, Chapter 2)
\be
W_{\s}(\mu_n,\mu_{n+1})=2^n W^2_{2}(\mu_n,\mu_{n+1}).
\ee
This formulation gives a useful alternative representation. Namely, the map
\be \Eq(isom.1)
\mu\to F_\mu^{-1}\equiv Q_\mu
\ee
provides an isometric bijection from the space of probability measures with finite second moments on $\R$ equipped with the Wasserstein-2-distance to the set $K\subset L^2([0,1])$ of non-decreasing square integrable functions on $[0,1]$. Note that $K$ is convex and closed. Thus, $K$ is a complete metric space. The fact that this map is a bijection is standard. Given a function $h\in K$, let $U$ be a uniformly distributed random variable on $[0,1]$. Then the law of $h(U)$ is a probability measure on $\R$ whose quantile function is $h$. We denote this law by $\nu_h$. A nice feature is that the two-norm is obviously continuous under $L^2$-convergence. Moreover, the $2$-norm squared is strictly convex and continuous on $K$. It remains to represent the interaction energy in terms of the quantiles.
But this is easy. For $h\in K$, and $\nu_h$ the probability measure with quantile $h$,
\be\Eq(psi.1)
I(\bar\t\ast \nu_h)=\int_0^1 \ddd s\int_{0}^1 \t(h(s)-h(t)) \equiv E(h)
\ee
with $\t$ given in \eqv(Tchoice). Since $h$ is monotone,
\be\Eq(psi.2)
\t(h(s)-h(t)) =\psi(\textrm{sign}(t-s)(h(t)-h(s))),
\ee 
where
$\psi(r)= (1-r)_+,\quad r\in \R_+$ is convex, and hence $E$ is convex on $K$. Moreover, $E$ is Lipschitz continuous and hence lower semicontinuous. The isometric mapping \eqv(isom.1)  of the Hilbert space has been used, for instance, in \cite{bonaschi2015}. Expositions are given in \cite{santambrogio2015}.

Combining these results, we see that to leading order in $n$, (minus) the logarithm of the densities of the transition kernels can be written as 
\be
S_n(\mu_n,\mu_{n+1})=2^{2(n+1)}\b I(\bar \t\ast \mu_{n+1})+2^{n} W_2^2(\mu_n,\mu_{n+1}).
\ee
What we are after is the sequence of probability measures $\mu_n$ such that 
\be\Eq(well.1)
\mu_{n+1}=\argmin_{\mu\in \MM^\PP_{1,n+1}(\R)} S_n(\mu_n,\mu).
\ee
Note that $S_n(\mu_n,\cdot)$ is strictly convex in quantile coordinates on the convex set of quantile functions of $\mathcal M^\PP_{1,n+1}(\mathbb R)$, so the minimiser in \eqv(well.1) exists and is unique (see \eqv(eq:Tn-argmin)
and Proposition \thv(prop:contraction)). This is to be distinguished from the most likely state of the Markov chain, which also involves the combinatorial term in \eqv(Kscal.2) and need not be unique (see Lemma~\thv(lem:approx-min)).

\section{Rescaling and the limiting functionals}
\label{sec:rescal}

From the heuristics outlined in Section~\ref{sec:intro}, we expect that the particles spread out over intervals of order $2^{n/3}$. Thus, to obtain convergence results, we need to rescale the empirical distributions by such a factor in space. Therefore we define
\be\Eq(rescaled.3)
\bar \mu_n(\ddd x) = 2^{-n} \sum_{i=1}^{2^n} \d_{2^{-n/3} x_i}(\ddd x),
\ee 
where $x_i$, $1 \leq i \leq 2^n$, are the atoms of $\mu_n$. The following lemma shows how the action behaves under rescaling. Define 
\be\Eq(rescaled.2)
\tilde S_n\left(\mu_{n-1},\mu_n\right)
=  2^{2n} \b\int_{\R} \,\mu_n(\ddd x) \int_{\R} \mu_n(\ddd y)\,\tau(x-y) 
+ W_\s(\mu_{n-1},\mu_{n}).
\ee
Define
\be
\tau_n(\cdot) = 2^{n/3} \tau(2^{n/3}\,\cdot\,), \qquad \bar{\tau}_n(\cdot) = 2^{n/3}\bar{\tau}(2^{n/3}\,\cdot\,),
\ee
and note that $\tau_n = \bar{\tau}_n \ast \bar{\tau}_n$.

\begin{lemma}\TH(rescaled.1) 
With the notation introduced in \eqv(rescaled.3) and \eqv(rescaled.2),
\be\Eq(SNscal.2)
\tilde S_n\big(\mu_{n-1},\mu_{n}\big) = 2^{5n/3}\bar S_n\big(\bar \mu_{n-1},\bar \mu_{n}\big),
\ee
with
\be\Eq(barSN.2)
\bar S_n\big(\mu,\nu\big) = \beta I(\bar{\tau}_n \ast \nu) + 2^{-5/3}\bar W_\s(\mu,\nu),
\ee
where
\be\Eq(Inudef)
I(\nu) = 
\begin{cases}
\int_{\mathbb R} f^2(x) \,\ddd x,
&\text{if $\nu(\ddd x) = f(x)\,\ddd x$,}\\
\infty, 
&\text{else,}
\end{cases}
\ee 
and
\be\Eq(rescaled.4)
\bar W_\s(\mu,\nu) = 
\int_0^1 \ddd t\,\left(2^{1/3} F_{\bar\nu}^{-1}(t)-F_{\bar\mu}^{-1}(t)\right)^2.
%
\ee
\end{lemma}

\begin{proof}
Since $\bar\mu_n$ is the image of $\mu_n$ under $x\mapsto 2^{-n/3}x$,
\be
2^{2n}\b\int_{\R}\mu_n(\ddd x)\int_{\R}\mu_n(\ddd y)\,\tau(x-y)
=2^{5n/3}\b\int_{\R}\bar\mu_n(\ddd x)\int_{\R}\bar\mu_n(\ddd y)\,\tau_n(x-y).
\ee
As $\tau_n=\bar\tau_n\ast\bar\tau_n$ and $\bar\tau_n$ is even, the right-hand
side equals $2^{5n/3}\b\, I(\bar\tau_n\ast\bar\mu_n)$. For the second term, note that
\be
F_{\mu_n}(z)=F_{\bar\mu_n}(2^{-n/3}z), \qquad z\in\R,
\ee
and hence $F_{\mu_n}^{-1}(t)=2^{n/3}F_{\bar\mu_n}^{-1}(t)$ for $t\in(0,1)$. Therefore
\bea
W_\s(\mu_{n-1},\mu_n)
&=&2^{n-1}\int_0^1\ddd t\,\left(F_{\mu_n}^{-1}(t)-F_{\mu_{n-1}}^{-1}(t)\right)^2
\nonumber\\
&=&2^{n-1}\,2^{2(n-1)/3}\int_0^1\ddd t\,
\left(2^{1/3}F_{\bar\mu_n}^{-1}(t)-F_{\bar\mu_{n-1}}^{-1}(t)\right)^2
\nonumber\\\Eq(quant.101)
&=&2^{5n/3}\,2^{-5/3}\,\bar W_\s(\bar\mu_{n-1},\bar\mu_n).
\eea
Adding the two terms gives the claim.
\end{proof}
\begin{remark} In the case of non-atomic measures, 
one also gets
\be
\bar W_\s(\bar\mu_{n-1},\bar\mu_n)
=\int_{\R} \bar\mu_{n-1}(\ddd x)\,
\left(2^{1/3}\,\l_{\bar\mu_{n-1},\bar\mu_n}(x)-x\right)^2,
\ee
with
\be\Eq(vfgscal)
\l_{\mu_{n-1},\mu_n}(x) = 2^{n/3}\,\l_{\bar \mu_{n-1},\bar \mu_n}(x\,2^{-(n-1)/3}).
\ee
\end{remark}

The minimisation problem takes the form
\be\Eq(replaced.201)
\bar \mu_n=\argmin_{\mu\in \MM^\PP_{1,n}(\R)}\left(\bar S_n(\bar\mu_{n-1},\mu)\right) .
\ee
This is a discrete time-dependent Jordan-Kinderlehrer-Otto scheme \cite{JKO1998}. One would expect that this recursion converges to the fixpoint of a limiting functional $\bar S_\infty$. As a first step, in the next section, we will identify the limiting functional, show that it has a unique fixpoint and identify it as the Barenblatt profile from Theorem \thv(main.1).

\section{The fixpoint for the limiting functional}
\label{sec:fixpoint}

From \eqv(barSN.2) we see that only the interaction term depends on $n$. Since $\bar\t_n$ is a Dirac sequence, $\lim_{n\to\infty} (\bar\t_n \ast \nu)(x) = \rho(x)$ in $L^2$ if and only if $\nu(\dd x) = \rho(x)\,\dd x$. Therefore the natural limiting functional is
\be
\bar S_\infty(\mu,\nu)
= \begin {cases} 
\b \int \rho(x)^2\ddd x+2^{-5/3} \bar W_\s(\mu,\nu),
&\text{if } \nu(\ddd x) = \rho(x)\, \ddd x, \text{ for some } \rho \in L^2(\R),\\ 
\infty, &\text{else}.
\end{cases}
\ee
Since $I$ is infinite on measures that are not absolutely continuous, we rewrite $\bar S_{\infty}$ in 
terms of the densities $f$ and  $g$ as 
\be\Eq(lim-dens.1)
\bar S_{\infty}(f,g) = \b \int_\R g(x)^2\,\ddd x + 2^{-5/3}  \bar W_{\s}(f,g).
\ee
The Wasserstein term can be written as
\be\Eq(wsig.1)
\bar W_{\s}(f,g) = \int_\R \ddd x\, f(x)\left(2^{1/3}\l_{f,g}(x)-x\right)^2,
\ee
where $\l_{f,g}$ is the optimal transport map between $f$ and $g$. $\l_{f,g}$ is determined by 
\be\Eq(vudef-dens.2) 
\int_{-\infty}^x f(y)\,\ddd y= \int_{-\infty}^{\l_{f,g}(x)} g(y)\, \ddd y.
\ee
Let $\PP_2^{ac}(\R)$ denote the space of square integrable probability densities with finite second moments. Define the map $T_\infty\colon\,\PP_2^{ac}(\R)\to\PP_2^{ac}(\R)$ by
\be\Eq(Tmap)
T_\infty(f) = \argmin_{g \in \PP_2^{ac}(\R)} \bar S_{\infty}(f,g),
\ee
which is well defined by Proposition \thv(prop:contraction) in Section 5. In this section, we prove that the unique fixpoint of the map $T_\infty$ is the Barenblatt profile in Theorem \thv(main.1). We will proceed in two steps. First, we show that the Barenblatt profile is a fixpoint. Second, we show that $T_\infty$ has a unique fixpoint.


\subsection{The Barenblatt profile is a fixpoint}

The key is to write $\bar W_\s$ in terms of the Wasserstein distance and second moments.

\begin{lemma}\TH(skewed.1) 
Define $m_2(f) \equiv \int_\R x^2f(x)\,\ddd x$, and recall that $\g=1-2^{-1/3}$. Then
\be\Eq(skewed.2)
\bar W_\s(f,g)=2^{1/3}W_2^2(f,g) +2^{2/3}\g m_2(g)-2^{1/3}\g m_2(f).
\ee
\end{lemma}

\begin{proof}
To prove the lemma, we only use the identity
\be
2^{-1/3}(2^{1/3}x-y)^2=(x-y)^2+(2^{1/3}-1)x^2+(2^{-1/3}-1)y^2,
\ee
for the integrand in \eqv(wsig.1) together with the fact that 
 $\int_\R f(x)\l_{f,g}(x)^2\,\ddd x=\int_\R x^2g(x)\,\ddd x$.
\end{proof}

Define a functional $G$ on $\PP_2^{ac}(\R)$ by
\be 
G(g) \equiv \b\, \|g\|_2^2 + \frac \g 2\int_\R x^2 g(x)\,\ddd x.
\ee
Then 
\be
\bar S_\infty(f,g) = G(g) + 2^{-4/3}W_2^2(f,g) - 2^{-4/3}\g m_2(f),
\ee
and so 
\be\Eq(HtoS)
\bar S_\infty(f,g)-\bar S_\infty(f,f)
= G(g) - G(f) + 2^{-4/3}W_2^2(f,g).
\ee
As a consequence, we have the following.

\begin{lemma} \TH(baren.2)
$G$ has a unique minimiser given by
\be\Eq(fixpoint.1)
f_\b(y) =  \frac {\g}{4\b} (r^2-y^2)_+, \qquad y \in \R,
\ee
with 
\be\Eq(lisa.2altrepeat)
r=(3\b/\g)^{1/3}.
\ee
\end {lemma}

\begin{proof}
We have
\be 
G(h) = \int_\R \left( \b (h(y))^2+\frac \g 2y^2 h(y)\right)\,\ddd y.
\ee
Fix $C>0$. For every $y\in\R$, the function $s \mapsto \beta s^2+(\tfrac{\gamma}{2}y^2-C)s$ is strictly convex on $[0,\infty)$ and attains its minimum there at the unique point $s_C(y) = (C-\tfrac{\gamma}{2}y^2)_+/(2\beta)$. Hence, for all $s \geq 0$,
\be
\beta s^2 + \big(\tfrac{\gamma}{2}y^2-C\big)s \geq -\frac{(C-\frac{\gamma}{2}y^2)_+^2}{4\beta},
\ee
with equality if and only if $s = s_C(y)$. Insert $s = h(y)$, integrate over $y$, and use $\int_\R h=1$:
\be
G(h)-C \geq -\frac{1}{4\beta} \int_\R\big(C-\tfrac{\gamma}{2}y^2\big)_+^2\,\dd y,
\ee
with equality if and only if $h = s_C$ a.e. The right-hand side does not depend on $h$. Now choose $C$ such that $\int_\R s_C = 1$. Writing $C=\tfrac{\gamma}{2}r^2$, we have $s_C(y) = \frac{\gamma}{4\beta}(r^2-y^2)_+$ and $\int_\R s_C = \frac{\gamma}{4\beta}\,\frac{4r^3}{3} = \frac{\gamma r^3}{3\beta}$. So $\int_\R s_C=1$ if and only if $r^3 = 3\beta/\gamma$, i.e., $s_C = f_\b$. Since $f_\b$ is itself a probability density, it attains the lower bound, which proves the claim.
\end{proof}

 The next lemma shows that $f_\b$ is the fixpoint we are after.
 
\begin{lemma}\TH(baren.1)
The function $f_\b$ is the unique minimiser of $\bar S_\infty(f_\b,\cdot)$
over $\PP_2^{ac}(\R)$. In particular, $T_\infty(f_\b)=f_\b$.
\end{lemma}

\begin{proof}
Let $g\in\PP_2^{ac}(\R)$ with $g\neq f_\b$. Since $W_2^2\geq 0$, \eqv(HtoS) and
Lemma \thv(baren.2) give
\be
\bar S_\infty(f_\b,g)-\bar S_\infty(f_\b,f_\b)\geq G(g)-G(f_\b)>0.
\ee
\end{proof}

\subsection{Uniqueness of the fixpoint of $T_\infty$}

It remains to show that $T_\infty$ has only one fixpoint. This will follow from a quadratic lower bound 
on the maps $\bar S_\infty(h,\cdot)$ at any minimiser.

\begin{lemma}
\label{lem:growth}
Let $p$ be a probability measure on $\R$ with $m_2(p)<\infty$, and let $u$ be a minimiser of $\Phi^p(g) \equiv \beta\,\|g\|_2^2+2^{-5/3}\bar W_\s(p,g)$ over $\cP_2^{\mathrm{ac}}(\R)$. Then, for all $v\in\cP_2^{\mathrm{ac}}(\R)$,
\begin{equation}
\label{eq:growth}
\Phi^p(v) \geq \Phi^p(u)+\tfrac12\,W_2^2(u,v).
\end{equation}
\end{lemma}

\begin{proof}
We may assume that $\Phi^p(v)<\infty$, since otherwise there is nothing to prove. Let $(u_t)_{t\in[0,1]}$ be the displacement interpolation between $u$ and $v$, i.e., $u_t$ is the measure with quantile functions $F^{-1}_{u_t}=(1-t)F^{-1}_u+tF^{-1}_v$. Using the identity
\be
(a-(1-t)b-tc)^2 = (1-t)(a-b)^2+t(a-c)^2-t(1-t)(b-c)^2,
\ee
with $a=F^{-1}_p$, $b=2^{1/3}F^{-1}_u$, $c=2^{1/3}F^{-1}_v$, and \eqv(quant.101), we obtain 
\begin{equation}
\label{eq:W1conv}
\bar W_\s(p,u_t) = (1-t)\bar W_\s(p,u)+t\,\bar W_\s(p,v)-2^{2/3}\,t(1-t)\,W_2^2(u,v).
\end{equation}
Moreover, $t\mapsto\|u_t\|_2^2$ is convex: the functional $\rho\mapsto\int_\R\rho^2\ddd x$ is displacement convex (see  \cite{McCann97}, Theorem 2.2). On $\R$ this is elementary: $\|u_t\|_2^2 = \int_0^1 \dd s/Q_{u_t}'(s)$, where $Q'$ is the density of the absolutely continuous part of $dQ$, and $x \mapsto 1/x$ is convex on
$(0,\infty)$. Hence, by minimality of $u$,
\be
\Phi^p(u) \leq \Phi^p(u_t) \leq (1-t)\Phi^p(u) + t\,\Phi^p(v) - \tfrac12\,t(1-t)\,W_2^2(u,v).
\ee
Rearranging and dividing by $t>0$, we get $\Phi^p(v)-\Phi^p(u)\ge\frac12(1-t)W_2^2(u,v)$. Letting $t \downarrow 0$, we obtain \eqref{eq:growth}.
\end{proof}

\begin{theorem}
\label{thm:unique}
$T_\infty$ has at most one fixpoint in $\cP_2^{\mathrm{ac}}(\R)$. Consequently, $f_\b$ in \eqref{fixpoint.1} is the unique fixpoint of $T_\infty$.
\end{theorem}

\begin{proof} 
Let $g_1,g_2$ be fixpoints, i.e., $g_i$ minimises $\Phi^{g_i}$. Lemma~\ref{lem:growth} with $p=g_1$, $u=g_1$, $v=g_2$ gives
\be
\beta\,\|g_2\|_2^2 + 2^{-5/3}\bar W_\s(g_1,g_2)-\beta\,\|g_1\|_2^2-2^{-5/3}\bar W_\s(g_1,g_1)
\geq \tfrac12W_2^2(g_1,g_2),
\ee
and the same with the roles of $g_1$ and $g_2$ exchanged. Adding the two inequalities, we see that the $\beta$-terms cancel and we get
\begin{equation}
\label{eq:four}
2^{-5/3}\bar W_\s(g_1,g_2) + 2^{-5/3}\bar W_\s(g_2,g_1) 
-2^{-5/3} \bar W_\s(g_1,g_1) - 2^{-5/3}\bar W_\s(g_2,g_2)
\geq W_2^2(g_1,g_2).
\end{equation}
Now we use Lemma \thv(skewed.1) to express $\bar W_\s$ in \eqv(eq:four). It turns out that all the second moments cancel out, and we are left with
\be
2^{-4/3}W_2^2(g_1,g_2) + 2^{-4/3}W_2^2(g_2,g_1) \geq \,W_2^2(g_1,g_2).
\ee
But this implies that $2^{-1/3}W_2^2(g_1,g_2) \geq W_2^2(g_1,g_2)$, which can only hold if $W_2^2(g_1,g_2)=0$, so $g_1=g_2$. Since we have seen that the Barenblatt profile $f_\b$ in Lemma \thv(baren.2) is a fixpoint, we have established the claim.
\end{proof}

\section{The JKO-scheme in Hilbert space}\label{sec:jko}

In Section~\ref{sec:fixpoint} we identified the unique fixpoint of the limiting functional $\bar S_\infty$. In this section, we prove convergence of the sequence of most likely trajectories to this fixpoint. This involves two issues: (1) We must prove the convergence of the JKO-scheme \eqv(replaced.201). (2) We must show that the error term in \eqv(Kscal.2) does not affect the outcome.

It will turn out to be convenient to work on the space of quantile functions $F^{-1}_\mu$ rather than on the Wasserstein space. The reason is that this allows us to formulate the problem in the context of \emph{proximal maps} and to benefit from the theory of these maps (see \cite{Bauschke}). In particular, it will provide a strict contraction property that will be crucial for proving convergence. Also, in this setting we can work directly on the space of point measures with exactly $2^n$ atoms of mass $2^{-n}$ in step $n$.


\subsection{The state space in quantile coordinates}

Let $H = L^2([0,1])$ with norm $\norm{\cdot}$ and inner product $\langle\cdot,\cdot\rangle$, and let $\K\subset H$ be the closed convex cone of non-decreasing functions. For $n\in\N_0$, let
\begin{equation}
\Vn=\Bigl\{q\in H\colon\, q \text{ is constant on } [k2^{-n},(k+1)2^{-n}),\ 0 \leq k<2^n\Bigr\},
\qquad \Kn=\K\cap\Vn.
\end{equation}
A probability measure on $\R$ has the form $2^{-n}\sum_{i=1}^{2^n}\delta_{x_i}$ (atoms may coincide) if and only if its quantile function lies in $\Kn$. The quantile function is $q = \sum_{k=0}^{2^n-1} x_{(k+1)}\mathbf 1_{[k2^{-n},(k+1)2^{-n})}$ with $x_{(1)}\leq\dots\leq x_{(2^n)}$ the order statistics. Thus, the rescaled empirical measure $\bar\mu_n$ corresponds to a unique $q_n\in\Kn$, and $\norm{q_n-q} = W_2(\bar\mu_n,\nu_q)$, for every $q\in\K$.

\begin{lemma}
\label{lem:Kn}
$\Kn$ is a closed convex cone in $H$, $\Kn\subset\K$, $\mathcal K_{n-1}\subset\Kn$, and $c\,\Kn = \Kn$, for every $c>0$.
\end{lemma}

\begin{proof}
$\Vn$ is a finite-dimensional, hence closed, linear subspace, and $\K$ is a closed convex cone. The intersection inherits both properties. Nestedness follows from $\mathcal V_{n-1}\subset\Vn$, and invariance under dilations from the cone property.
\end{proof}


\subsection{The energy}

Recall from \eqv(psi.1) and \eqv(psi.2) the representation of the energy in terms of the quantile functions. In the rescaled picture, this becomes
\be\Eq(eq:En)
E_n(q) \equiv I(\bar\t_n\ast \nu_q) 
= \int_0^1 \int_0^1 \psi_n\bigl(\operatorname{sign}(t-s)(q(t)-q(s))\bigr)\,\dd s\,\dd t,
\qquad q\in \K,
\ee
with  $\psi_n(r) = 2^{n/3}(1-2^{n/3}r)_+$, $r\in\R$. We also write 
\be
\Eq(Einfty)
E_\infty(q) = I(\nu_q),
\ee
with $I(\nu)$ defined in \eqv(Inudef).

The following lemma collects the crucial properties of $E_n$.

\begin{lemma}
\label{lem:energy}
$\mbox{}$
\begin{itemize}
\item[(i)] For all $n\in \N$, $E_n$ is convex, non-negative and Lipschitz on $\K$: for all $q,q'\in \K$,
\begin{equation}
\label{eq:Lip}
 |E_n(q)-E_n(q')| \leq 2\,2^{2n/3}\,\|q-q'\|_1.
\end{equation}
\item[(ii)] $E_\infty$ is convex, lower semi-continuous, non-negative, and not identically $\infty$ on $\K$.
\item[(iii)] $E_n(q) \leq E_\infty(q)$, for all $q\in\K$ and $n\in\N$.
\item[(iv)] For $q\in\K$, let $r_n\in\K$ be the quantile function of $\tb_n*\nu_q$. Then
\begin{equation}
\label{eq:smoothing}
 E_\infty(r_n) = E_n(q) \qquad \text{and} \qquad \norm{r_n-q} \leq \frac{2^{-n/3}}{\sqrt{12}} .
\end{equation}
\end{itemize}
\end{lemma}

\begin{proof}
(i) $\psi_n$ is the maximum of an affine function and $0$, hence convex, and it is Lipschitz with constant $2^{2n/3}$. The map $q\mapsto \operatorname{sign}(t-s)(q(t)-q(s))$ is linear, so $E_n$ is convex, and $|E_n(q)-E_n(q')| \leq 2^{2n/3}\int_0^1 \dd s \int_0^1 \dd t\,|(q-q')(t)-(q-q')(s)| \leq 2\,2^{2n/3}\|{q-q'}\|_1$.\\
(ii) For convexity we use the representation
\begin{equation}
\label{eq:Einfty-quantile}
E_\infty(q) = \int_0^1\frac{\dd s}{q'(s)},
\end{equation}
where $q'$ is the a.e.\ derivative of $q$: if $\nu_q=\rho\,\dd x$, then $\int_\R\rho^2(x)\,\ddd x = \int_0^1\rho(q(s))\,\ddd s$ and $\rho(q(s))\,q'(s)=1$, for a.e.\ $s$, while $\nu_q$ fails to be absolutely continuous if and only if $q'=0$ on a set of positive measure. Thus $E_\infty$ is a convex functional of the linear map $q\mapsto q'$ and so convex.
Lower semi-continuity follows from the dual representation
\begin{equation}
\label{eq:duality}
I(\nu) = \sup_{\phi\in C_c^\infty(\R)}\left(2\int_\R\phi\,\dd\nu-\int_\R\phi^2\,\dd x\right).
\end{equation}
From this we obtain that,  if $q_k\to q$ in $H$, then $q_k(U)\to q(U)$ in $L^2$, so $\nu_{q_k}\Rightarrow\nu_q$, and $I$ is a supremum of weakly continuous functionals. $E_\infty$ is finite at the quantile function of the uniform law on $[0,1]$.\\
(iii) If $E_\infty(q)=\infty$, then there is nothing to prove. Otherwise $\nu_q=\rho\,\dd x$, and Young's inequality gives $\|{\tb_n*\rho}\|_{2}\le\|{\tb_n}\|_{1}\norm{\rho} = \norm{\rho}$.\\
(iv) The measure $\tb_n*\nu_q$ has bounded density, so $E_\infty(r_n) = I(\tb_n*\nu_q) = E_n(q)$. For the second claim, let $X\sim\nu_q$ and let $Y$ be independent of $X$ and uniformly distributed on 
$[- 2^{-n/3-1}, 2^{-n/3-1}]$, i.e., with density $\tb_n$. Then $X+Y$ has law $\tb_n*\nu_q$, and since the quantile map is an isometry, $\norm{r_n-q} = W_2(\tb_n*\nu_q,\nu_q) \leq \mathbb E [Y^2]^{1/2}=2^{-n/3}/\sqrt{12}$.
\end{proof}


\subsection{Proximal form of the recursion}

Set
\begin{equation}
f_n=2^{2/3}\beta E_n(2^{-1/3}\,\cdot\,)+\chi_{\Kn},\qquad
f_\infty=2^{2/3}\beta E_\infty(2^{-1/3}\,\cdot\,)+\chi_{\K},
\end{equation}
where 
\be \Eq(ind.1)
\chi_A(q)\equiv 
\begin{cases}
\infty, &\text{if } q \not\in A,\\
0, &\text{else}.
\end{cases}
\ee
Note that $\chi_{\KK_n}$ is convex and lower semi-continuous.

We will place ourselves in the setting of \emph{proximal maps} or \emph{proximity operators}. For an exposition of this theory, see the monograph by Bauschke and Combettes \cite{Bauschke}. For a  convex, lower semi-continuous, proper function $f\colon\,H\to(-\infty,+\infty]$,
\be\Eq(prox-def.1)
\prox_f(x) = \argmin_{y\in H} \bigl(f(y)+\tfrac12\norm{y-x}^2\bigr),
\ee
is well-defined and is called a proximal map (see \cite[Definition 12.24]{Bauschke}). Note first that, as in Lemma \ref{lem:growth}, we get a quadratic lower bound.
 
\begin{lemma}\TH(lem:growth-2)
Let $f$ be as above and set, for $x\in H$ fixed, $\Phi(y)\equiv f(y)+\frac 12\norm{y-x}^2$. Then $p\equiv \prox_f(x)$ is the unique minimiser of $\Phi$ and 
\be\Eq(lem:growth.3)
\Phi(y)-\Phi(p) \geq \tfrac 12\norm{y-p}^2,\quad \forall y\in H.
\ee
\end{lemma}
 
\begin{proof} 
The claim is a direct consequence of \cite[Proposition 12.26]{Bauschke}.
\end{proof}
 
Next, \cite[Definition 4.1]{Bauschke} states that an operator $T$ on a Hilbert space $H$ is \emph{firmly nonexpansive} on $D\subset H$ if, for all $q,q'\in D$, 
\be
\Eq(firm.1)
\|T(q)-T(q')\|^2 + \|(q-T(q))-(q'-T(q'))\|^2 \leq \|q-q'\|^2.
\ee
But \eqv(firm.1) is equivalent to 
\be
\Eq(firm.2)
\|T(q)-T(q')\|^2 \leq \langle q-q',T(q)-T(q')\rangle.
\ee

\begin{lemma}\TH(firm.3) 
If $f$ is convex, lower semi-continuous, and proper, then $\prox_f$ is firmly nonexpansive.
\end{lemma}

\begin{proof}  
See \cite[Proposition 12.28]{Bauschke}.
\end{proof}

We now return to our problem. Define 
\begin{equation}
\label{eq:Tn}
T_n(x) = 2^{-1/3}\prox_{f_n}(x),\qquad n\in\N\cup\{\infty\},\, x\in H.
\end{equation}
Clearly $\prox_{f_n}$ are proximal maps for all $n \in \N\cup \{\infty\}$. Moreover, with $y=2^{1/3}q$ and multiplying by $2^{-2/3}$ we see that
\begin{equation}
\label{eq:Tn-argmin}
 T_n(x) = \argmin_{q\in\Kn} \Bigl(\beta E_n(q)+2^{-5/3}\norm{2^{1/3}q-x}^2\Bigr).
\end{equation}
The recursion \eqv(replaced.201) translated into $H$ is exactly
\be\Eq(replaced.202)
q_n=T_n(q_{n-1}).
\ee

By Lemma \thv(rescaled.1), for $x=q_{n-1}$ the functional in \eqref{eq:Tn-argmin} is, up to an additive constant, $2^{-5n/3}$ times the leading-order action $S_n$ of Section~\ref{sec:opttrans}, restricted to its
true state space.

\begin{proposition}
\TH(prop:contraction)
For every $n\in\N\cup\{\infty\}$, $T_n$ is well-defined on $H$, maps $H$ into $\Kn$ (respectively, $\K$), and
\begin{equation}
\label{eq:contraction}
\norm{T_n(x)-T_n(x')} \leq 2^{-1/3}\norm{x-x'} \qquad\forall\,x,x'\in H.
\end{equation}
In particular, $T_\infty$ has a unique fixpoint $q^*\in\K$.
\end{proposition}

\begin{proof}
By Lemmas~\ref{lem:Kn} and~\ref{lem:energy}, $f_n$ is convex, lower semi-continuous (indeed continuous on $\Kn$), proper and non-negative. The same holds for $f_\infty$. So $\prox_{f_n}$ are proximal maps, and hence firmly nonexpansive. This gives \eqv(eq:contraction). Since $\K$ is a complete metric space, the Banach fixpoint theorem for $T_\infty$ gives the last claim.
\end{proof}

\begin{remark} 
{\rm $T_\infty$ was defined in Section~\ref{sec:fixpoint} on the space of probability densities. We use the same notation here for the map on $H$.}
\end{remark}

By \eqv(eq:Tn-argmin) with $n=\infty$, and since $E_\infty=\infty$ on measures that are not absolutely continuous, $T_\infty(Q_f) = Q_{T_\infty(f)}$, for every $f$, where on the right-hand side $T_\infty$ is the map \eqv(Tmap). By Lemma \thv(baren.1), $Q_{f_\b}$ is therefore a fixpoint of $T_\infty$ on $H$ and, by Proposition \thv(prop:contraction), $q^*=Q_{f_\b}$, i.e.\ $\nu_{q^*}$ has density $f_\beta$.


\subsection{Convergence of $T_n$}

The first step to prove convergence of the sequence $q_n$ is to show that $T_n$ applied to the fixpoint of $T_\infty$ is close to the fixpoint. 
It also justifies that $\bar S_\infty$ as chosen in Section~\ref{sec:fixpoint} is the good choice. Note that for different choices of the interaction this might not be the case.

\begin{proposition}
\label{prop:consistency}
There is a constant $C<\infty$, depending only on $\beta$, such that
\begin{equation}
\label{eq:eps.1}
\varepsilon_n := \norm{T_n(q^*)-q^*}\le C\,2^{-n/3}, \qquad n\in\N .
\end{equation}
\end{proposition}

\begin{proof}
We set $p=2^{1/3}q^* = \prox_{f_\infty}(q^*)$ and $p_n=\prox_{f_n}(q^*)$, so that $\varepsilon_n = 2^{-1/3}\norm{p_n-p}$. Take the map $\Phi_n$ with $x=q^*$, i.e., $\Phi_n(y) \equiv f_n(y) + \frac12\norm{y-q^*}^2$, for $n\in\N\cup\{\infty\}$. Then $2^{1/3}T_n(q^*) = p_n$. We have already identified $q^*$ as the quantile function of the Barenblatt profile, which is supported on $[-r,r]$ with $r=(3\b/\g)^{1/3}$. Hence $q^*$ takes values in $[-r,r]$ and $p$ is non-decreasing with total increase $\TV(p)\le 2^{4/3}r$, and $\|{p-q^*}\|_\infty\le(2^{1/3}-1)r$.
It would be nice if we could bound 
\be
\tfrac12\|p_n-p\|_2^2\leq \Phi_n(p)-\Phi_n(p_n).
\ee 
But since $p_n$ is the minimiser of $\Phi_n$ on $\Kn$, 
we have the quadratic lower bound 
\be\Eq(qlb.1)
\tfrac12\|q-p_n\|_2^2\leq \Phi_n(q)-\Phi_n(p_n),
\ee
only for $q\in \Vn$. But this is not a problem. Indeed, let $\Pi_n$ denote the orthogonal projection onto $\Vn$, i.e., averaging over dyadic intervals of length $2^{-n}$. This maps $\K$ into $\Kn$. For a non-decreasing bounded function $g$, on each
dyadic interval $J$ we have $\int_J|g-\Pi_ng|\ddd t\le|J|\osc_Jg$, where $\osc_Jg$ denotes the oscillation of $g$ over the interval $J$.
Moreover, using the explicit form of the function $f_\b$,
we can easily verify that the oscillation of $q^*=F_\b^{-1}$ over intervals of
length $2^{-n}$ is bounded by $C2^{-n/2}$.
To see why, note that the distribution function $F_\b$ varies the slowest at the boundaries of the support of $f_\b$. Then 
\be 
F_\b(-r+\e)-F_\b(-r) =\frac {\g}{4\b}\left(r^2\e-\frac{(-r+\e)^3-(-r)^3}{3}\right)
=\frac {\g}{4\b}\left(
r\e^2-\tfrac 13 \e^3\right).
\ee
Setting this equal to $2^{-n}$ and solving for $\e$, we get $\e=C2^{-n/2}$. 
So this is the maximal variation of $F^{-1}_\b$ over an interval of length $2^{-n}$, and gives
\bea\label{eq:dyadic}
&&  \|{\Pi_np-p}\|_{1}\le 2^{-n}\TV(p),\\\Eq(eq:dyadic.2)
&& \norm{\Pi_np-p}^2\le\|{\Pi_np-p}\|_\infty\|{\Pi_np-p}\|_{1}\le 2^{-3n/2}C\TV(p) .
\eea
We now choose $q=\Pi_np$ in \eqv(qlb.1), so 
\be\Eq(particular.1)
\tfrac12\|\Pi_np-p_n\|_2^2\leq \Phi_n(\Pi_np)-\Phi_n(p_n).
\ee
On the other hand, 
\be\Eq(already.1)
\|\Pi_np-p\|^2_2\leq C2^{-3n/2},
\ee
and, by the triangle inequality
\be\Eq(triangle.101)
\|p-p_n\|_2\leq \|\Pi_np-p_n\|_2+\|\Pi_np-p\|_2,
\ee
we will be done if we show that 
\eqv(particular.1) is bounded by $C2^{-2n/3}$. To that end, write 
\be\Eq(alldifference.1)
\Phi_n(\Pi_np)-\Phi_n(p_n)=\left(\Phi_n(\Pi_np)-\Phi_\infty(p)\right)+\left(\Phi_\infty(p)-\Phi_n(p_n)\right).
\ee
For the first difference we have, by definition 
\be\Eq(nicedifference.1)
\Phi_n(\Pi_np)-\Phi_\infty(p)= 2^{2/3}\b\left( E_n(2^{-1/3}\Pi_n p)-E_\infty(2^{-1/3} p)\right)
+\tfrac 12 \|\Pi_np-q^*\|_2^2-\tfrac 12 \|p-q^*\|_2^2.
\ee

We first deal with the energy terms. Set $\hat f_\beta=\nu_{2^{-1/3}\Pi_np}=\nu_{\Pi_nq^*}$, i.e., the measure obtained from projecting the quantile function of the Barenblatt profile $f_\b$ to $\Vn$. We have
\be
E_n(2^{-1/3}\Pi_n p)=\|\tb_n \ast \hat f_\b\|_2^2
=\|\tb_n \ast f_\b+\tb_n \ast \hat f_\b-\tb_n \ast f_\b\|_2^2
\leq \left(\|\tb_n \ast f_\b\|_2 +\|\tb_n \ast( \hat f_\b-f_\b)\|_2\right)^2.
\ee
Let $\hat F_\b$ be the distribution function of $\hat f_\b$. For $x$ between
$q^*(k2^{-n})$ and $q^*((k+1)2^{-n})$, both $F_\b(x)$ and $\hat F_\b(x)$ lie in
$[k2^{-n},(k+1)2^{-n}]$. Hence, $\|F_\b-\hat F_\b\|_\infty\leq 2^{-n}$. For
a.e.\ $x$, with $h_n=2^{-n/3-1}$,
\be
(\tb_n\ast\nu)(x)=2^{n/3}\left(F_\nu(x+h_n)-F_\nu(x-h_n)\right),
\ee
we get
\be
|\tb_n\ast(f_\b-\hat f_\b)(x)|\leq 2\,2^{n/3}2^{-n}=2\,2^{-2n/3}.
\ee
Moreover, both $f_\b$ and $\hat f_\b$ are supported in $[-r,r]$, so
$\tb_n\ast(\hat f_\b-f_\b)$ vanishes for $|x|>r+h_n$, and hence
\be
\|\tb_n \ast( \hat f_\b-f_\b)\|_2^2 \leq 4(2r+2)2^{-4n/3}.
\ee
From here we get that 
\be\Eq(niceenergy.1)
E_n(2^{-1/3}\Pi_n p) \leq \|\tb_n \ast f_\b\|_2^2+   C 2^{-2n/3} \|\tb_n \ast f_\b\|_2 +C2^{-4n/3}.
\ee
By Young's inequality,
\be
\|\tb_n\ast f_\b\|_2\leq \|f_\b\|_2,
\ee
so that 
\be\Eq(niceenergy.2)
E_n(2^{-1/3}\Pi_n p) \leq E_\infty(2^{-1/3}p)+   C 2^{-2n/3} \|f_\b\|_2 +C2^{-4n/3}.
\ee
Therefore, the difference of the energies is bounded by $O(2^{-2n/3})$.

We next deal with the difference of the norms. Estimate 
\bea\Eq(nicenorm.1)
\tfrac12\norm{\Pi_np-q^*}^2-\tfrac12\norm{p-q^*}^2
&=& \tfrac 12\norm{\Pi_np-p}^2+\langle \Pi_np-p,p-q^*\rangle\\\nonumber
&=& 
\left(\tfrac12-\g\right)\norm{\Pi_np-p}^2
\leq C 2^{-3n/2},
\eea
since  $p-q^*=\g p$ and $\langle\Pi_np-p,p\rangle= -\|\Pi_np-p\|_2^2$.
Inserting \eqv(niceenergy.2) and \eqv(nicenorm.1) into \eqv(nicedifference.1), we get
\be\Eq(niceenergy.3)
\Phi_n(\Pi_np)-\Phi_\infty(p)
\leq C2^{-2n/3}.
\ee
Turning to the second difference in \eqv(alldifference.1), recall that 
\be
\Phi_n(p_n)=2^{2/3}\b\, \|\tb_n\ast \nu_{2^{-1/3}p_n}\|_2^2+\tfrac 12 \|p_n-q^*\|_2^2.
\ee
By the duality formula \eqv(eq:duality), we obtain the inequality
\be
 \|\tb_n\ast \nu_{2^{-1/3}p_n}\|_2^2\geq 2\int_\R (\tb_n\ast f_\b)(x)\,\ddd \nu_{2^{-1/3}p_n}(x) - \int_\R f_\b^2(x)\,\ddd x.
 \ee
Using the explicit form of $f_\b$, we see that a straightforward computation yields the explicit bound
\be
(\tb_n\ast f_\b)(x)\geq  \frac \g{4\b}\left(r^2-x^2\right)-\frac \g{48\b}2^{-2n/3}.
\ee
For $|x|\leq r$, the right-hand side is $f_\b(x)-\frac \g{48\b}2^{-2n/3}$, while for $|x|>r$ it is enough to use that
$(\tb_n\ast f_\b)(x)\geq  0=f_\b(x)$.
Hence, 
\bea\nonumber
\int_\R (\tb_n\ast f_\b)(x)\,\ddd \nu_{2^{-1/3}p_n}(x) &\geq& \int_\R f_\b(x)\, \ddd \nu_{2^{-1/3}p_n}(x) -\frac \g{48\b}2^{-2n/3}\\
&\geq& \frac \g{4\b}r^2-\frac \g{4\b}m_2(\nu_{2^{-1/3}p_n})-\frac \g{48\b}2^{-2n/3}.
\eea
Therefore, 
\be
2^{-2/3}\Phi_n(p_n)\geq \frac \g{2}r^2-\frac \g{2}m_2(\nu_{2^{-1/3}p_n})-\frac \g{24}2^{-2n/3}-\b\,\|f_\b\|_2^2+2^{-2/3}\tfrac 12 \|p_n-q^*\|_2^2.
\ee
To deal with the last summand, we return to \eqv(skewed.2) and write
\bea\nonumber
2^{-2/3}\tfrac 12 \|p_n-q^*\|_2^2&=& 2^{-5/3}\bar W_\s(f_\b,\nu_{2^{-1/3}p_n})\\
&=&2^{-4/3} W_2^2(f_\b,\nu_{2^{-1/3}p_n})+\tfrac \g2m_2(\nu_{2^{-1/3}p_n})-2^{-4/3}\g m_2(f_\b).
\eea
Thus, 
\be
2^{-2/3}\Phi_n(p_n)\geq \frac \g2r^2-2^{-4/3}\g m_2(f_\b)-\b\,\|f_\b\|_2^2-\frac{\g}{24}2^{-2n/3}.
\ee
On the other hand,
\be
2^{-2/3}\Phi_\infty(p)=\b\,\|f_\b\|_2^2 +2^{-2/3}\tfrac 12\|p-q^*\|_2^2 = \b\,\|f_\b\|_2^2 +\tfrac \g2m_2(f_\b)-2^{-4/3}\g m_2(f_\b).
\ee
Thus,
\be\Eq(relaxed.1)
2^{-2/3}\left(\Phi_\infty(p)-\Phi_n( p_n)\right) \leq 2\b\|f_\b\|_2^2 -\tfrac \g2\left(r^2-m_2(f_\b)\right)+
\frac{\g}{24}2^{-2n/3}=\frac{\g}{24}2^{-2n/3}.
\ee
In the last equality we used that 
\be\Eq(verymagic.1)
\tfrac \g2\left(r^2-m_2(f_\b)\right)=2\b \|f_\b\|_2^2.
\ee
Combining \eqv(alldifference.1), \eqv(niceenergy.3) and \eqv(relaxed.1) with
\eqv(particular.1)--\eqv(triangle.101), we arrive at the assertion of the proposition.
\end{proof}

\subsection{Convergence of the JKO-scheme}

Let $(q_n)_{n\in\N}$ be the sequence with $q_n=T_n(q_{n-1})$ with initial condition $q_0$, the quantile function of $\d_0$. We have all that is needed to prove convergence of this sequence to $q^*$ in $L^2$.

\begin{lemma}\TH(lem:jko.1)
 Let $q_n$ be defined above, and $q^*$ be the quantile function of the Barenblatt profile. Then there is a constant $C<\infty$ such that, for all $n\in \N$,
\be\Eq(first-conv.1)
\|q_n-q^*\|_2\leq Cn2^{-n/3}.
\ee
\end{lemma}

\begin{proof} 
Set $e_n \equiv \|q_n-q^*\|_2$. Then 
\be\Eq(jko.2)
e_n = \|T_n(q_{n-1})-q^*\|_2\leq \|T_n(q_{n-1})-T_n(q^*)\|_2+\|T_n(q^*)-q^*\|_2.
\ee
Since $T_n$ is a contraction (see Proposition \thv(prop:contraction)),
\be
\|T_n(q_{n-1})-T_n(q^*)\|_2\leq 2^{-1/3}\|q_{n-1}-q^*\|_2=2^{-1/3}e_{n-1}.
\ee
By Proposition \thv(prop:consistency),
\be
\|T_n(q^*)-q^*\|_2\leq C 2^{-n/3}.
\ee
So 
\be
e_n\leq 2^{-1/3} e_{n-1}+ C2^{-n/3}.
\ee
Iteration gives
\be\Eq(jko.4)
e_n\leq 2^{-n/3} e_0+C\sum_{k=1}^n2^{-(n-k)/3}2^{-k/3}=2^{-n/3}(e_0+Cn),
\ee
where
\be
e_0 = \norm{q^*} = \left(\int_\R x^2f_\beta(x)\,\dd x\right)^{1/2}<\infty.
\ee
This proves \eqv(first-conv.1) (all the $C$ are different). 
\end{proof}


\subsection{The true transition and the combinatorial term}

In Lemma \thv(lem:optmass), the true transition kernels of the process have been shown to be given in terms of the Wasserstein distance, up to an error that arises from replacing the sum over all possible pairings of particles by the optimal pairing. We now show that this error is indeed negligible, by making precise what the most likely state is. Fix $n\in\N$ and an ordered configuration $x=(x_1 \leq \dots \leq x_{2^{n-1}})$ of the particles at time $n-1$. By Lemma~\ref{lem:trans}, the ordered configuration $y=(y_1\le\dots\le y_{2^n})$ at time $n$ has Lebesgue density proportional to
\begin{equation}\Eq(kn.1)
k_n(x,y)\,\eee^{-\beta I_n(y)}, \qquad
k_n(x,y) = \sum_{\pi\in S(2^n)}(2\pi)^{-2^{n-1}} \eee^{-W_\pi(x,y)},
\end{equation}
with $W_\pi$ as in \eqv(Wpidefs.2). The most likely state is any maximiser
\begin{equation}\label{eq:true-step}
  y^{(n)}\in\argmax_{y_1\le\dots\le y_{2^n}} k_n(x,y)\,\eee^{-\beta I_n(y)} .
\end{equation}
Since the density is continuous, and since $W_\sigma$ grows quadratically while
$I_n\geq 0$ and the remaining factor is bounded (see \eqref{eq:rho.1} below),
a maximiser exists. We do not claim that it is unique.

Let $\sigma$ be the ordered matching of Lemma~\thv(lem:optmass). Since every term in $k_n$ is at
most the term with $\pi=\sigma$, we have
\begin{equation}\label{eq:rho}
  -\ln k_n(x,y)=W_\sigma(x,y)-\varrho_n(x,y)+2^{n-1}\ln(2\pi),
  \ee
  where $\varrho_n(x,y)$ satisfies the bounds
  \be\Eq(eq:rho.1)
  0\le\varrho_n(x,y)=\ln\!\sum_{\pi}\eee^{-(W_\pi-W_\sigma)(x,y)}\le\ln\bigl((2^n)!\bigr).
\ee
Let $q_{n-1}\in\mathcal K_{n-1}$ and $q_n\in\Kn$ be the rescaled quantile functions
of $x$ and $y$. By \eqref{eq:rho}, \eqv(emp.2) and Lemma~\thv(rescaled.1),
\begin{equation}\label{eq:true-functional}
  -\ln\bigl(k_n(x,y)\,\eee^{-\beta I_n(y)}\bigr)
  =2^{5n/3}\Bigl(\beta E_n(q_n)+2^{-5/3}\norm{2^{1/3}q_n-q_{n-1}}^2\Bigr)-\varrho_n(x,y)+c_n,
\end{equation}
where $c_n$ does not depend on $y$: it collects $2^{n-1}\ln(2\pi)$ and the diagonal
correction $-\b 2^n\tau(0)$ in \eqv(emp.2), which is constant on the state space.

\begin{lemma}\label{lem:approx-min}
Let $q_{n-1}\in\K_{n-1}$, and let $q_n$ be the rescaled quantile function of any
maximiser in \eqref{eq:true-step}. Then
\begin{equation}\label{eq:eta}
  \norm{q_n-T_n(q_{n-1})}\le\eta_n:=2^{-1/3}\sqrt{2\delta_n},
  \ee
  where
  \be
  \delta_n=2^{2/3-5n/3}\ln\bigl((2^n)!\bigr)\le 2^{2/3}(\ln 2)\;n\,2^{-2n/3}.
\end{equation}
In particular, $\eta_n=O(\sqrt n\,2^{-n/3})$.
\end{lemma}

\begin{proof}
Write $y=2^{1/3}q$ and $\Phi_n(y)=f_n(y)+\frac12\norm{y-q_{n-1}}^2$. Multiplying
\eqref{eq:true-functional} by $2^{2/3-5n/3}$, we see that $\hat p=2^{1/3}q_n$
minimises $\Phi_n-g_n$ over $\Kn$, with $g_n=2^{2/3-5n/3}\varrho_n$ and
$0\le g_n\le\delta_n$. Let $p=\prox_{f_n}(q_{n-1})$. Then
\be
\Phi_n(\hat p)-g_n(\hat p)\le\Phi_n(p)-g_n(p),
\ee
and  hence
\be\Phi_n(\hat p)-\Phi_n(p)\le g_n(\hat p)-g_n(p)\le\delta_n.
\ee
 By
Lemma~\ref{lem:growth-2}, $\frac12\norm{\hat p-p}^2\le\delta_n$, and dividing by
$2^{1/3}$ we get \eqref{eq:eta}. The bound on $\delta_n$ follows from
$\ln(N!)\le N\ln N$ with $N=2^n$.
\end{proof}

\begin{remark}
{\rm Lemma~\ref{lem:approx-min} makes Remark~\thv(rem:obs) rigorous. The perturbation $\varrho_n$ is
not convex, so the most likely state need not be unique. But all maximisers lie
within $\eta_n$ of the unique minimiser of the convex leading-order problem.}
\end{remark}

\subsection{Convergence of the most likely trajectory}
To conclude the proof of Theorem \thv(main.1), we only have to combine the estimate from Lemma \thv(lem:jko.1) on the convergence of the JKO scheme with Lemma \thv(lem:approx-min).
In this section,  $q_n$ refers to 
quantile functions of maximisers of the full transition kernels rather than to the iterates of $T_n$.

\begin{theorem}\label{thm:convergence}
Let $q_0=0$ and, for $n\in\N$, let $q_n\in\Kn$ be the rescaled quantile function of
any most likely state \eqref{eq:true-step} given $q_{n-1}$. Let $\mu^*=\nu_{q^*}$
be the measure with density $f_\beta$. Then there is a $C<\infty$ such that
\begin{equation}\label{eq:rate}
  W_2(\bar\mu_n,\mu^*)=\norm{q_n-q^*}\le C\,n^{3/2}2^{-n/3}\qquad\forall\,n\in\N.
\end{equation}
\end{theorem}

\begin{proof}
As before, let $e_n=\norm{q_n-q^*}$. We only have to add the error term from 
Lemma~\ref{lem:approx-min}
to \eqv(jko.2).
Using the triangle inequality,  
we get
\begin{equation}\Eq(contraction.201)
  e_n\leq\norm{q_n-T_n(q_{n-1})}+\norm{T_n(q_{n-1})-T_n(q^*)}+\norm{T_n(q^*)-q^*}
  \le\eta_n+2^{-1/3} e_{n-1}+\varepsilon_n .
\end{equation}
With $\eta_n=Cn^{1/2}2^{-n/3}$, this gives
\be
e_n\leq e_02^{-n/3}+C2^{-n/3}\sum_{k=1}^n k^{1/2} \leq 2^{-n/3} Cn^{3/2},
\ee
 which proves the claim.
\end{proof}

Theorem \thv(thm:convergence) implies Theorem \thv(main.1).

\section{Typical trajectories of the branching process}
\label{sec:typical}

Theorem \thv(thm:convergence) describes the \emph{most likely} trajectory. In this section we show that the same contraction argument also controls the \emph{typical} trajectories of the process under $P^{(\b)}$. To achieve this, we have to juggle between the law of the original process defined on particle configurations and the law of the rescaled empirical distributions and their quantile functions, respectively. 

Let us briefly recall the notation. For given $n$, set $N \equiv 2^n$. The particle process at time $n$ is an element of $\R^N$.  Any such configuration can be ordered. The set of ordered configurations is 
\be
\cC_N=\{y\in\R^N\colon\, y_1 \leq y_2 \leq \dots \leq y_N\},
\ee
which is a closed convex cone in $\R^N$. This set is in one-to-one correspondence with the set $\K_n\subset H$ of quantile functions via the map $y\to q_y$, which is the linear bijection from $\cC_N$ onto $\K_n$, 
\begin{equation}
\label{eq:qy}
q_y = 2^{-n/3} \sum_{k=1}^{N} y_k\,1_{[(k-1)2^{-n},k2^{-n})} \in \K_n.
\end{equation}
The quantile functions are in turn in one-to-one correspondence with the rescaled empirical 
measures
\be
\bar L_n\equiv \frac 1N\sum_{i=1}^N\d_{2^{-n/3}y_i}\in \MM^\PP_{1,n}(\R).
\ee
Note that the metrics on these three spaces are related by
\begin{equation}
\label{eq:isometry}
\|q_y-q_{y'}\| = 2^{-5n/6}\,|y-y'|,\qquad y,y' \in \cC_N,
\end{equation}
where $|\cdot|$ is the Euclidean norm on $\R^N$, so that
$\|q_n-q^*\|=W_2(\bar L_n,\mu^*)$.
 
We will see that the transition laws on $\K_n$ strongly concentrate near their means, which in turn are extremely close to the sequence of most likely profiles we have analysed in the last section. To show this, it is convenient to consider the transition laws on the set $\cC_N$, where they are close to log-concave measures. Before we go through this rigorously, let us explain the heuristics.

\medskip\noindent
\emph{Heuristics.} Let us first explain in simple terms why the trajectories of the process should remain close to the most likely ones. Apart from the error stemming from the summation over permutations, we have seen that the transition probabilities on the quantile functions, up to constants and normalisation, have density
\be\Eq(potential.1)
\exp\left(-2^{5n/3} \left(\b E_n(q)+2^{-5/3}\|2^{1/3}q-q_{n-1}\|_2^2\right)\right).
\ee
By the quadratic lower bounds \eqv(lem:growth.3), these are roughly
\be
\exp\left(-2^{5n/3}\tfrac 12 \|q-T_n(q_{n-1})\|^2_2\right)=\exp\left(- \tfrac 12|y_q-y_{T_n(q_{n-1})}|^2\right).
\ee
Thinking of this as a Gaussian measure on $\R^N$, we see that 
\be
\E\left[|y_q-y_{T_n(q_{n-1})}|^2\right]\approx 2^n,
\ee
and hence 
\be
\E \left[\|q-T_n(q_{n-1})\|_2^2\right] \approx 2^n2^{-5n/3}=2^{-2n/3}.
\ee
In words, the variance of the $n$-th generation around the most likely configuration is around $2^{-2n/3}$. From this we readily conclude the convergence towards the Barenblatt profile. It is not very difficult to turn this heuristic into a rigorous proof. 

\medskip\noindent
\emph{Rigorous proof.} From \eqv(potential.1) we can infer the approximate transition densities on the space $\cC_N$, namely, as $\frac 1{Z^{(\b)}}\exp(-V_n(y)) \1_{\cC_N}$, where 
\be\Eq(potential.2)
V_n(y) = 2^{5n/3} \left(\b E_n(q_y)+\tfrac 12 \left\|q_y-  2^{-1/3}q_{n-1}\right\|_2^2\right).
\ee
The point is that 
\be 
\b E_n(q_y)+\tfrac 12 \left\|q_y-  2^{-1/3}q_{n-1}\right\|_2^2
=\tfrac 12\|q_y\|_2^2 + \b E_n(q_y) - 2^{-1/3}\langle q_y,q_{n-1}\rangle + \tfrac12\,2^{-2/3}\|q_{n-1}\|_2^2.
\ee
Now, 
\be
R_n(y)\equiv 2^{5n/3}\left(\b E_n(q_y) - 2^{-1/3}\langle q_y,q_{n-1}\rangle + \tfrac122^{-2/3}\|q_{n-1}\|_2^2\right),
\ee 
is convex, and 
\be\Eq(log-conv.101)
V_n(y)=\tfrac 12|y|^2 +R_n(y).
\ee 
These are standard examples of \emph{log-concave measures}, which satisfy good concentration properties (see, e.g.\ \cite{Ledoux2001}). Such measures essentially behave as if they were standard Gaussian.

The following lemma collects two standard properties of such measures. We state them in the form used here, namely restricted to a convex set and with a potential that is only locally Lipschitz. 

\begin{lemma}
\label{lem:logconcave}
Let $C\subset\R^d$ be a closed convex set with non-empty interior. Let $V:\,\R^d\to\R$ be locally Lipschitz, and let $V-\frac12|\cdot|^2$ be convex on $C$. Let $\mu(\dd y) = Z^{-1} \eee^{-V(y)}1_C(y)\,\dd y$, and let $p$ be the (unique) minimiser of $V$ on $C$. Then the following hold:
\begin{enumerate}
\item[(i)] $\displaystyle\int_{\R^d} |y-p|^2\,\mu(\dd y) \leq d$.
\item[(ii)] For every $L$-Lipschitz function $F\colon\,\R^d\to\R$ and every $r\ge0$,
\be\Eq(tail.1)
\mu\Big(F \geq \int_{\R^d} F\,\dd\mu + r\Big) \leq \exp\left(-\frac{r^2}{2L^2}\right).
\ee
\end{enumerate}
\end{lemma}

\begin{proof}
(i) The proof comes in three steps.

\medskip\noindent
\emph{Quadratic growth.} The assumptions on $V$ guarantee the existence of a unique minimiser. The potential $V$ grows quadratically around the minimiser $p$. Namely, for $y \in C$ and $t \in (0,1]$, by using convexity we get
\be
V(p) \leq V(p+t(y-p))\le(1-t)V(p)+tV(y)-\tfrac12t(1-t)|y-p|^2 .
\ee
 Dividing by $t$ and letting $t \downarrow 0$, we get $V(y)-V(p) \geq \frac12 |y-p|^2$. 

\medskip\noindent
\emph{A monotonicity inequality.} The function $U = V - \frac12|\cdot-p|^2$ differs from $V - \frac12|\cdot|^2$ by an affine function, so it is convex on $C$. By the previous step, $U(y)\geq U(p)$, for all $y\in C$. 
By  Rademacher's theorem 
\cite{Rademacher} (see Rudin \cite{Rudin}, Chapter 7), $V$ is a.e. differentiable in $\operatorname{int}C$.
Let $y\in\operatorname{int}C$ be a point where $V$ is differentiable. Then convexity of $U$ along the segment $[y,p] \subset C$ gives $\langle\nabla U(y),y-p \rangle \geq U(y)-U(p)\geq 0$. Since $\nabla V(y) = \nabla U(y)+(y-p)$, we obtain
\begin{equation}
\label{eq:monotone}
\langle\nabla V(y),y-p\rangle \geq |y-p|^2 \qquad\text{for a.e. } y \in C.
\end{equation}

\medskip\noindent
\emph{Integration by parts.} Let $B_\rho$ be the open ball of radius $\rho$ around $0$. The set $D_\rho = C \cap B_\rho$ is bounded, convex, and for $\rho$ large its interior is non-empty, so it is a Lipschitz domain. The vector field $\Phi(y)=(y-p)\,\eee^{-V(y)}$ is locally Lipschitz, with $\operatorname{div}\Phi = (d-\langle\nabla V,y-p\rangle)\,\eee^{-V}$ a.e. By the divergence theorem,
\bea\nonumber
&&\int_{D_\rho}\big(d-\langle\nabla V(y),y-p\rangle\big)\,\eee^{-V(y)}\,\dd y\\
&&= \int_{\partial C\cap B_\rho}\langle y-p,n(y)\rangle\, \eee^{-V}\,\dd S
+ \int_{C\cap\partial B_\rho}\left\langle y-p,\frac{y}{\rho}\right\rangle\, \eee^{-V}\,\dd S .
\eea
Here, $n$ is the outward unit normal of $C$, which exists $dS$-a.e.\ on $\partial C$. Since $C$ is convex and $p \in C$, we have $\langle n(y),p-y\rangle \leq 0$, and so the first boundary integral is non-negative. Since $V(y)\geq V(p)+\frac12|y-p|^2$, the second boundary integral is bounded in absolute value by $(\rho+|p|)\,|\partial B_\rho|\, \eee^{-V(p)-(\rho-|p|)^2/2}\to0$ as $\rho\to\infty$. Hence
\be
\int_{D_\rho} \langle\nabla V(y),y-p\rangle\, \eee^{-V(y)}\,\dd y \leq d\,Z+o(1),
\qquad \rho\to\infty.
\ee
By \eqref{eq:monotone}, the integrand on the left is non-negative. So, by monotone convergence, and using \eqref{eq:monotone} once more, we get $\int_C|y-p|^2\eee^{-V}\ddd y \leq \int_C\langle\nabla V,y-p\rangle\, \eee^{-V} \ddd y\leq d\,Z$, which is (i).

\medskip\noindent
(ii) Write $\mu = \eee^{-W}\gamma_d$, where $\gamma_d$ is the standard Gaussian measure on $\R^d$, and further $W=V-\frac12|\cdot|^2+\mathrm{const}$ on $C$, $W = \infty$ off $C$. Then $W$ is convex. By Caffarelli's contraction theorem \cite{Caffarelli-2000}, the Brenier map $S$ pushing $\gamma_d$ forward to $\mu$ is $1$-Lipschitz. Hence $F\circ S$ is $L$-Lipschitz, and $\int_{\R^d} F\,\dd\mu = \int_{\R^d} (F \circ S)\,\dd\gamma_d$.  
Since the Gaussian measure satisfies the log-Sobolev inequality, the Herbst argument 
applied to $F\circ S$ gives the tail bound \eqv(tail.1) (see
Theorem 5.3 in \cite{Ledoux2001}). 
\end{proof}


\subsection{The one-step law}

We now return to the exact transition kernel. Fix $n \in \N$, and let $x$ be the ordered configuration at time $n-1$, with rescaled quantile function $q_{n-1} \in \K_{n-1}$. 

\begin{lemma}
\label{s6:lem:onestep}
Let $\cF_{n-1}$ denote the $\s$-algebra generated by the particle positions up to time $n-1$. Then the following hold:
\begin{enumerate}
\item[(i)] Conditionally on $\cF_{n-1}$,  the probability of the ordered configuration $y$ at time $n$ has Lebesgue density on $\cC_N$ of the form
\begin{equation}
\label{eq:density}
\frac{1}{Z^{(\b)}_n(x)}\,\eee^{\varrho_n(x,y)-V_n(y)}\,1_{\cC_N}(y),
\qquad 0 \leq \varrho_n(x,y) \leq \ln\left((2^n)!\right),
\end{equation}
where $x$ denotes the ordered particle configuration at time $n-1$, $\varrho_n$ is the function in \eqv(eq:rho) and the partition function $Z^{(\b)}_n(x)$ depends only on $x$ (see \eqv(markov.5)).
\item[(ii)] 
$V_n-\frac12|\cdot|^2$ is convex on $\cC_N$. The unique minimiser $p_n$ of $V_n$ on $\cC_N$ satisfies $q_{p_n}=T_n(q_{n-1})$, where $q_{n-1}$ is the quantile function corresponding to $x$.
\end{enumerate}
\end{lemma}

\begin{proof} 
(i) Since the process is Markov, the conditional law given $\cF_{n-1}$ depends only on the configuration at time $n-1$. By \eqv(kn.1), the probability of the ordered configuration at time $n$ has Lebesgue density on $\cC_N$ proportional to $k_n(x,y)\,\eee^{-\beta I_n(y)}$. By \eqv(eq:true-functional), this equals $\eee^{\varrho_n(x,y)-V_n(y)-c_n}$, with $c_n$ independent of $y$. The bounds on $\varrho_n$ are \eqv(eq:rho.1).\\
(ii) We have already seen in \eqv(log-conv.101) that $V_n-\tfrac12 |\cdot |^2$ is convex. By \eqv(eq:Tn-argmin) and \eqv(eq:isometry), the minimiser of $V_n$ on $\cC_N$ is the point $p_n$ with $q_{p_n}=T_n(q_{n-1})$.
\end{proof}

Using  Lemma \thv(lem:logconcave), we now get the expected concentration around the optimal configuration in each step.

\begin{proposition}
\label{prop:onestep}
Let $\xi_n = \|q_n-T_n(q_{n-1})\|$. For all $n\in\N$ and $r\ge0$,
\begin{equation}
\label{eq:onestep}
P^{(\b)}\left(\xi_n\ge2^{-n/3}+r\,\big|\,\cF_{n-1}\right)
\le(2^n)!\,\exp\left(-\frac{2^{5n/3}r^2}{2}\right) \qquad\text{a.s.}
\end{equation}
In particular, for every $\lambda \geq 0$,
\begin{equation}
\label{eq:onestep2}
P^{(\b)}\left(\xi_n \geq (1+\lambda\sqrt n)\,2^{-n/3}\,\big|\,\cF_{n-1}\right)
\leq \exp\left(-n2^n\big(\tfrac{\lambda^2}{2}-\ln2\big)\right).
\end{equation}
\end{proposition}

\begin{proof}
Let $\mu_n(\dd y) = Z_n^{-1}\,\eee^{-V_n(y)}1_{\cC_N}(y)\,\dd y$. By Lemma~\ref{s6:lem:onestep}(i), for every Borel set $A\subset\cC_N$,
\be
P^{(\b)}(y \in A \mid \cF_{n-1})
=\frac{\int_A \eee^{\varrho_n}\,\dd\mu_n}{\int_{\cC_N} \eee^{\varrho_n}\,\dd\mu_n}
\leq \eee^{\sup\varrho_n-\inf\varrho_n}\,\mu_n(A)\le(2^n)!\;\mu_n(A).
\ee
By Lemma~\ref{s6:lem:onestep}(ii), we may apply Lemma~\ref{lem:logconcave} with $C=\cC_N$, $d=N=2^n$, $V=V_n$ and $p=p_n$. Let $F(y)=2^{-5n/6}|y-p_n|$. By \eqref{eq:isometry}, $F(y)=\|q_y-T_n(q_{n-1})\|$, for $y\in\cC_N$, so $\xi_n=F(y)$. $F$ is $2^{-5n/6}$-Lipschitz on $\R^N$. By Lemma~\ref{lem:logconcave}(i),
\be
\int_{\R^N} F\,\dd\mu_n \leq\left(\int_{\R^N} F^2\,\dd\mu_n\right)^{1/2} \leq 2^{-5n/6}\,2^{n/2} = 2^{-n/3}.
\ee
Therefore, Lemma~\thv(lem:logconcave)(ii) implies
\be
\mu_n\left(F \geq 2^{-n/3}+r\right) \leq \exp\left(-r^2/(2\,2^{-5n/3})\right),
\ee
which proves \eqref{eq:onestep}. For \eqref{eq:onestep2}, take $r = \lambda\sqrt n\,2^{-n/3}$ and use
$\ln((2^n)!) \leq2^n\ln(2^n) = n2^n\ln2$.
\end{proof}


\subsection{Convergence of typical trajectories}

Proposition \thv(prop:onestep) shows that, in each step $n$, the distance of the next
profile from the optimal one exceeds a large multiple of $\sqrt n\,2^{-n/3}$ only with
probability at most $\exp(-cn2^n)$. This easily allows us to show almost sure
convergence to the Barenblatt profile.

We write $e_n = \|q_n-q^*\| = W_2(\bar L_n,\mu^*)$, so that
\be
e_0=\|q^*\|_2=\left(\int_\R x^2f_\beta(x)\,\dd x\right)^{1/2}=r/\sqrt5 .
\ee
Let $C$ denote the constant in Proposition \thv(prop:consistency), so that $\varepsilon_n = \|T_n(q^*)-q^*\| \leq C2^{-n/3}$. Put
$
A = e_0+C+1.
$

\begin{theorem}\label{thm:typical}
$\mbox{}$
\begin{enumerate}
\item[(i)] For every $\lambda\ge2$,
\begin{equation}\label{eq:tail}
P^{(\b)}\left(\sup_{n\in\N} n^{-3/2}2^{n/3}\,W_2(\bar L_n,\mu^*)>A+\lambda\right)
\leq 8\,\eee^{-\lambda^2}.
\end{equation}
\item[(ii)] $P^{(\b)}$-almost surely, $W_2(\bar L_n,\mu^*) = O(n^{3/2}2^{-n/3})$.  In particular,
$\bar L_n\to\mu^*$ almost surely, in $W_2$ and weakly.
\item[(iii)] Let $\epsilon>0$, and let $n>7$ be such that $\epsilon\, n^{-3/2}2^{n/3} \geq 2A+4$.
Then
\begin{equation}
\label{eq:eps}
P^{(\b)}\left(\sup_{m\ge n}W_2(\bar L_m,\mu^*)>\epsilon\right)
\leq 8\exp\left(-\frac{\epsilon^2\,2^{2n/3}}{4n^3}\right).
\end{equation}
\end{enumerate}
\end{theorem}

\begin{proof}
(i) The proof uses pathwise recursion. The argument leading to \eqv(contraction.201) uses only that $q_n\in \K_n$, together with Propositions \thv(prop:contraction) and \thv(prop:consistency).  It gives, for every realisation of the process and every $n\in\N$,
\be
e_n \leq \xi_n+2^{-1/3} e_{n-1}+\varepsilon_n .
\ee
Iterating, we get
\begin{equation}
\label{eq:iter}
e_n \leq 2^{-n/3}e_0 + \sum_{k=1}^n 2^{-(n-k)/3}\varepsilon_k + \sum_{k=1}^n 2^{-(n-k)/3} \xi_k .
\end{equation}
The first two terms are already controlled by \eqv(eq:rate). For the last term, we need to look at an event with high probability on which the $\xi_n$ are controlled. This is done with the help of Proposition \thv(prop:onestep). 

Define, for $\lambda \geq 2$,
\be\Eq(iter.1)
G_n(\lambda) = \Big\{\xi_k \leq (1+\lambda\sqrt k)\,2^{-k/3}\,\,\forall\,k \geq n\Big\}.
\ee
On $G_1(\lambda)$, the last sum in \eqref{eq:iter} is bounded by
\be\Eq(iter.2)
2^{-n/3} \sum_{k=1}^n (1+\lambda\sqrt k) \leq 2^{-n/3}\big(n+\lambda n^{3/2}\big).
\ee
Hence $e_n \leq (A+\lambda)n^{3/2}2^{-n/3}$, for all $n\in\N_0$ on $G_1(\lambda)$. For $n=0$ this
is trivial. The events $G_n$ are very likely. Indeed, let $s = \frac{\lambda^2}{2}-\ln2\ge2-\ln2$. A union bound gives, with 
\eqref{eq:onestep2},
\bea\Eq(iter.3)
\nonumber
P^{(\b)}\big(G_n(\lambda)^c\big)
&\leq& \sum_{k\ge n}E^{(\b)}\Big[P^{(\b)}\big(\xi_k>(1+\lambda\sqrt k) 2^{-k/3}\,\big|\,\cF_{k-1}\big)\Big]\\
&\leq& \sum_{k\ge n}\eee^{-sk2^k}\le2\,\eee^{-sn2^n}.
\eea
The last step holds because consecutive terms have ratio $\eee^{-s2^k(k+2)} \leq \eee^{-6s}<\frac12$. For $n=1$ this gives $P^{(\b)}(G_1(\lambda)^c)\le2\eee^{-2s} = 8\eee^{-\lambda^2}$, which proves (i).\\
(ii) By (i), $P^{(\b)}(\sup_n n^{-3/2}2^{n/3} e_n=\infty) \leq \inf_{\lambda \geq 2} 8\eee^{-\lambda^2} = 0$.\\
(iii)  Put $\lambda_n = \epsilon n^{-3/2}2^{n/3}-A$. Since $m\mapsto m^{-3/2}2^{m/3}$
is increasing for $m\geq 7$,
\be
\left\{\sup_{m \geq n} e_m>\epsilon\right\}\subset
\left\{\sup_{m \geq n} m^{-3/2}2^{m/3} e_m>\epsilon\,n^{-3/2}2^{n/3}\right\}
= \left\{\sup_{m \geq n} m^{-3/2}2^{m/3} e_m>A+\lambda_n\right\}.
\ee
The assumption $\epsilon n^{-3/2}2^{n/3} \geq 2A+4$ implies $\lambda_n\ge2$ and
$\lambda_n \geq \tfrac 12\epsilon n^{-3/2} 2^{n/3}$. Now apply (i).\end{proof}

\begin{remark}
\label{rem:typical}
{\rm The proof gives more than (iii). From any time $n$ onward, the probability that some step $m \geq n$ satisfies $\xi_m > (1+\lambda\sqrt m)\,2^{-m/3}$ is at most $2\exp(-n2^n(\lambda^2/2-\ln2))$. On the complement, $e_m \leq 2^{-(m-n)/3} e_n + (\text{const})\,m^{3/2}2^{-m/3}$, for all $m \geq n$. So once the rescaled profile is close to $\mu^*$, it stays close, except on an event of probability $\exp(-cn2^n)$.}
\end{remark}

\noindent\textbf{Statement on use of AI.} 
The writing of this paper was assisted by Claude Opus 5.5. The main contribution of Claude was to suggest an analysis of the JKO-recursion \eqv(replaced.201) on the quantile  functions in the Hilbert space $L^2([0,1])$, and the use of the theory of proximal maps, which provides the crucial contraction property of Proposition \thv(prop:contraction). Claude also proposed the use of Caffarelli's contraction theorem. The proofs proposed by Claude have been entirely rewritten by the authors.


\begin{thebibliography}{10}

\bibitem{ABBS}
E.~A\"\i{}d\'ekon, J.~Berestycki, E.~Brunet, and Z.~Shi.
\newblock Branching {B}rownian motion seen from its tip.
\newblock {\em Probab. Theor. Rel. Fields}, 157:405--451, 2013.

\bibitem{ambrosioGradientFlowsMetric2008}
L.~Ambrosio, N.~Gigli, and G.~Savar\'e.
\newblock {\em Gradient Flows in Metric Spaces and in the Space of Probability
  Measures}.
\newblock Lectures in Mathematics {{ETH Z\"urich}}. Birkh\"auser, 2nd edition,
  2008.

\bibitem{ABK_G}
L.-P. Arguin, A.~Bovier, and N.~Kistler.
\newblock Genealogy of extremal particles of branching {B}rownian motion.
\newblock {\em Comm. Pure Appl. Math.}, 64(12):1647--1676, 2011.

\bibitem{ABK_P}
L.-P. Arguin, A.~Bovier, and N.~Kistler.
\newblock Poissonian statistics in the extremal process of branching {B}rownian
  motion.
\newblock {\em Ann. Appl. Probab.}, 22(4):1693--1711, 2012.

\bibitem{ABK_E}
L.-P. Arguin, A.~Bovier, and N.~Kistler.
\newblock The extremal process of branching {B}rownian motion.
\newblock {\em Probab. Theor. Rel. Fields}, 157:535--574, 2013.

\bibitem{Barenblatt1996}
G.~I. Barenblatt.
\newblock {\em Scaling, self-similarity, and intermediate asymptotics},
  volume~14 of {\em Cambridge Texts in Applied Mathematics}.
\newblock Cambridge University Press, Cambridge, 1996.

\bibitem{Bauschke}
H.~H. Bauschke and P.~L. Combettes.
\newblock {\em Convex analysis and monotone operator theory in {H}ilbert
  spaces}.
\newblock CMS Books in Mathematics/Ouvrages de Math\'{e}matiques de la SMC.
  Springer, Cham, second edition, 2017.

\bibitem{bonaschi2015}
G.~A. Bonaschi, J.~A. Carrillo, M.~Di~Francesco, and M.~A. Peletier.
\newblock Equivalence of gradient flows and entropy solutions for singular
  nonlocal interaction equations in 1{D}.
\newblock {\em ESAIM Control Optim. Calc. Var.}, 21(2):414--441, 2015.

\bibitem{bbm-book}
A.~Bovier.
\newblock {\em Gaussian Processes on Trees. From Spin Glasses to Branching
  Brownian Motion}, volume 163 of {\em Cambridge Studies in Advanced
  Mathematics}.
\newblock Cambridge University Press, Cambridge, 2017.

\bibitem{BovHar23}
A.~Bovier and L.~Hartung.
\newblock Branching {B}rownian motion with self-repulsion.
\newblock {\em Ann. Henri Poincar\'{e}}, 24(3):931--956, 2023.

\bibitem{BHdH2024}
A.~Bovier, L.~Hartung, and F.~den Hollander.
\newblock Branching random walk with self-repulsion.
\newblock {\em arXiv e-print}, arXiv:2407.15533, 2024.

\bibitem{B_M}
M.~Bramson.
\newblock Maximal displacement of branching {B}rownian motion.
\newblock {\em Comm. Pure Appl. Math.}, 31(5):531--581, 1978.

\bibitem{BD97}
E.~Brunet and B.~Derrida.
\newblock Shift in the velocity of a front due to a cutoff.
\newblock {\em Phys. Rev. E (3)}, 56(3, part A):2597--2604, 1997.

\bibitem{Caffarelli-2000}
L.~A. Caffarelli.
\newblock Monotonicity properties of optimal transportation and the {FKG} and
  related inequalities.
\newblock {\em Comm. Math. Phys.}, 214(3):547--563, 2000.

\bibitem{chauvin88}
B.~Chauvin and A.~Rouault.
\newblock K{PP} equation and supercritical branching {B}rownian motion in the
  subcritical speed area. {A}pplication to spatial trees.
\newblock {\em Probab. Theor. Relat. Fields}, 80(2):299--314, 1988.

\bibitem{chauvin90}
B.~Chauvin and A.~Rouault.
\newblock Supercritical branching {B}rownian motion and {K}-{P}-{P} equation in
  the critical speed-area.
\newblock {\em Math. Nachr.}, 149:41--59, 1990.

\bibitem{CHL17}
A.~Cortines, L.~Hartung, and O.~Louidor.
\newblock The structure of extreme level sets in branching {B}rownian motion.
\newblock {\em Ann. Probab.}, 47(4):2257--2302, 2019.

\bibitem{CorMal17}
A.~Cortines and B.~Mallein.
\newblock A {$N$}-branching random walk with random selection.
\newblock {\em ALEA Lat. Am. J. Probab. Math. Stat.}, 14(1):117--137, 2017.

\bibitem{JKO1998}
R.~Jordan, D.~Kinderlehrer, and F.~Otto.
\newblock The variational formulation of the {F}okker-{P}lanck equation.
\newblock {\em SIAM J. Math. Anal.}, 29(1):1--17, 1998.

\bibitem{LS}
S.~P. Lalley and T.~Sellke.
\newblock A conditional limit theorem for the frontier of a branching
  {B}rownian motion.
\newblock {\em Ann. Probab.}, 15(3):1052--1061, 1987.

\bibitem{Ledoux2001}
M.~Ledoux.
\newblock {\em The concentration of measure phenomenon}, volume~89 of {\em
  Mathematical Surveys and Monographs}.
\newblock American Mathematical Society, Providence, RI, 2001.

\bibitem{maillard2020}
P.~Maillard and J.~Schweinsberg.
\newblock Yaglom-type limit theorems for branching {B}rownian motion with
  absorption.
\newblock {\em Ann. H. Lebesgue}, 5:921--985, 2022.

\bibitem{Mallein17}
B.~Mallein.
\newblock Branching random walk with selection at critical rate.
\newblock {\em Bernoulli}, 23(3):1784--1821, 2017.

\bibitem{McCann97}
R.~J. McCann.
\newblock A convexity principle for interacting gases.
\newblock {\em Adv. Math.}, 128(1):153--179, 1997.

\bibitem{RacRus98}
S.~Rachev and L.~R\"uschendorf.
\newblock {\em Mass {T}ransportation {P}roblems, {V}olume 1: {T}heory}.
\newblock Probability and Its Applications. Springer, 1998.

\bibitem{Rademacher}
H.~Rademacher.
\newblock \"{U}ber partielle und totale {D}ifferenzierbarkeit von {F}unktionen
  mehrerer {V}ariabeln und \"{u}ber die {T}ransformation der {D}oppelintegrale.
\newblock {\em Math. Ann.}, 79(4):340--359, 1919.

\bibitem{Rudin}
W.~Rudin.
\newblock {\em Real and complex analysis}.
\newblock McGraw-Hill Book Co., New York, third edition, 1987.

\bibitem{santambrogio2015}
F.~Santambrogio.
\newblock {\em Optimal transport for applied mathematicians}, volume~87 of {\em
  Progress in Nonlinear Differential Equations and their Applications}.
\newblock Birkh\"{a}user/Springer, Cham, 2015.

\end{thebibliography}
\end{document}